\documentclass{article}
\usepackage{amsthm,amsmath,amsfonts,amssymb,hyperref,xcolor}
\usepackage{vmargin}
\setmarginsrb{2cm}{1cm}{2cm}{3cm}{1cm}{1cm}{2cm}{2cm}

\numberwithin{equation}{section}
\newtheorem{Theorem}{Theorem}[section]
\newtheorem{Lemma}[Theorem]{Lemma}
\newtheorem{Proposition}[Theorem]{Proposition}
\newtheorem{Corollary}[Theorem]{Corollary}

\newtheorem{Remark}[Theorem]{Remark}
\renewcommand{\leq}{\leqslant}

\renewcommand{\geq}{\geqslant}

\renewcommand{\div}{\operatorname{div}}

\begin{document}

\title{Controlling a nematic liquid crystal flow through its director field}
\author{Arnab Roy\thanks{BCAM, Basque Center for Applied Mathematics, Mazarredo 14, E48009 Bilbao, Bizkaia, Spain, and IKERBASQUE, Basque Foundation for Science, Plaza Euskadi 5, 48009 Bilbao, Bizkaia, Spain ({\tt aroy@bcamath.org}).}
\and
Takéo Takahashi\thanks{Université de Lorraine, CNRS, Inria, IECL, F-54000 Nancy, France ({\tt takeo.takahashi@inria.fr}).}}
\date{\today}

\maketitle

\begin{abstract}
We investigate the local exact controllability to a constant
equilibrium of a simplified Ericksen--Leslie system describing
the flow of an incompressible nematic liquid crystal in two
and three space dimensions. The controls act exclusively on
the director equation. For directors taking values in
$\mathbb{S}^1$, we establish the controllability of the coupled
system by means of a single scalar control.
Since the director acts on the fluid only through a quadratic coupling term, the system linearized around this equilibrium is not null controllable.
To overcome this difficulty, we use the return method: we construct a reference trajectory with zero fluid velocity for which the linearized fluid equation becomes a Stokes system with a scalar control acting along a prescribed direction depending on time and space.
A suitable choice of this direction allows us to recover all
the components of the Laplacian of the adjoint velocity from
a single scalar observation. Combining a Carleman estimate
with weighted regularity estimates and a fixed-point argument,
we obtain the desired controllability result. We also establish
the corresponding result for directors taking values in
$\mathbb{S}^2$, using two scalar controls.
\end{abstract}



\section{Introduction}\label{S04}
Let $\Omega\subset \mathbb{R}^n$, $n=2,3$, be a bounded smooth domain, let $\omega$ be a nonempty open subset of $\Omega$ and let $T>0$.
We fix a constant director $d^*\in \mathbb{S}^1$, where $\mathbb{S}^1:=\left\{d\in \mathbb{R}^2 \ : \ |d|=1\right\}$.
We consider the following simplified Ericksen--Leslie system describing the motion of an incompressible nematic liquid crystal:
\begin{equation}\label{00.68}
\left\{\begin{array}{ll}
\partial_t v-\Delta v+(v\cdot \nabla)v+\nabla p=-\div \left(\nabla d\odot \nabla d\right) & \text{in} \ (0,T)\times \Omega,\\
\div v=0 & \text{in} \ (0,T)\times \Omega,\\
v=0 & \text{on} \ (0,T)\times \partial\Omega,\\
v(0,\cdot)=v^0 & \text{in} \ \Omega,
\end{array}\right.
\end{equation}
\begin{equation}\label{00.69}
\left\{\begin{array}{ll}
\partial_t d-\gamma\Delta d+(v\cdot \nabla)d=\gamma|\nabla d|^2d+1_{\omega}f & \text{in} \ (0,T)\times \Omega,\\
|d|=1 & \text{in} \ (0,T)\times \Omega,\\
d=d^* & \text{on} \ (0,T)\times \partial\Omega,\\
d(0,\cdot)=d^0 & \text{in} \ \Omega.
\end{array}\right.
\end{equation}
Here, $v=(v_1,\ldots,v_n)$ denotes the fluid velocity, $p$ is the pressure, and $d=(d_1,d_2)$ represents the molecular orientation of the liquid crystal.
The constant $\gamma>0$ is given and, for simplicity, the other physical coefficients have been normalized to one.
The Ericksen stress tensor $\nabla d\odot \nabla d$ is defined by
$$
\left(\nabla d\odot \nabla d\right)_{i,j}:=\partial_{x_i} d\cdot \partial_{x_j} d=\sum_{k=1}^2 \partial_{x_i} d_k\partial_{x_j} d_k \quad (i,j\in \{1,\ldots,n\}).
$$
The function $f$ is a vector-valued control acting only on the director equation and supported in the control region $\omega$.
\begin{Remark}\label{R01}
We note that the pointwise constraint $|d|=1$ imposes a compatibility condition on the control. Indeed, differentiating the identity $|d|^2=1$, we obtain
$$
d\cdot \partial_t d=0, \quad d\cdot \partial_{x_i} d=0 \quad (i\in \{1,\ldots,n\}), \quad d\cdot \Delta d=-|\nabla d|^2.
$$
Consequently, taking the scalar product of the first equation of \eqref{00.69} with $d$, we deduce that
\begin{equation}\label{00.70}
f\cdot d=0 \quad \text{in} \ (0,T)\times \omega.
\end{equation}
Thus, the control must belong to the tangent space to $\mathbb{S}^1$ at $d$.
\end{Remark}
Note that $(v,d)=(0,d^*)$ is a stationary solution of \eqref{00.68}--\eqref{00.69} (with $f=0$).
The main objective of this work is to investigate the local exact controllability of \eqref{00.68}--\eqref{00.69} to this equilibrium by means of a control acting only on the director equation.
More precisely, given initial data $(v^0,d^0)$ sufficiently close to $(0,d^*)$ in suitable functional spaces, we seek a control $f$ satisfying \eqref{00.70} such that the corresponding solution of \eqref{00.68}--\eqref{00.69} satisfies
\begin{equation}\label{00.71}
v(T,\cdot)=0, \quad d(T,\cdot)=d^* \quad \text{in} \ \Omega.
\end{equation}

\subsection{Parametrization of the director field}
For $d=(d_1,d_2)\in \mathbb{R}^2$, we write $d^\perp:=(-d_2,d_1)$. We look for the director field in the form
\begin{equation}\label{00.72}
d=(\cos \theta)d^*+(\sin \theta)\left(d^*\right)^\perp \quad \text{in} \ (0,T)\times \Omega,
\end{equation}
where $\theta$ is a scalar function. Then $|d|=1$, $d^\perp=-(\sin \theta)d^*+(\cos \theta)\left(d^*\right)^\perp$, and $\theta=0$ corresponds to the constant director $d^*$.

For the initial condition, let $r>n+2$ and assume that
$$
d^0\in W^{2-2/r,r}(\Omega)^2, \quad \left|d^0\right|=1 \quad \text{in} \ \Omega, \quad d^0=d^* \quad \text{on} \ \partial\Omega.
$$
Since $W^{2-2/r,r}(\Omega)\subset C^0(\overline{\Omega})$, if $\left\|d^0-d^*\right\|_{W^{2-2/r,r}(\Omega)^2}$ is sufficiently small, then $d^0\cdot d^*>0$ in $\overline{\Omega}$ and we can set
\begin{equation}\label{00.75}
\theta^0:=\arctan\left(\frac{d^0\cdot \left(d^*\right)^\perp}{d^0\cdot d^*}\right),
\end{equation}
so that $d^0=\left(\cos \theta^0\right)d^*+\left(\sin \theta^0\right)\left(d^*\right)^\perp$ in $\Omega$ and $\theta^0=0$ on $\partial\Omega$.
Moreover, since $W^{2-2/r,r}(\Omega)$ is an algebra which is stable under composition with smooth functions, we have $\theta^0\in W^{2-2/r,r}(\Omega)$ and
\begin{equation}\label{00.76}
\left\|\theta^0\right\|_{W^{2-2/r,r}(\Omega)}\leq C\left\|d^0-d^*\right\|_{W^{2-2/r,r}(\Omega)^2},
\end{equation}
for some constant $C>0$ independent of $d^0$.

Differentiating \eqref{00.72}, we obtain
$$
\partial_t d=\left(\partial_t \theta\right)d^\perp, \quad \partial_{x_i} d=\left(\partial_{x_i} \theta\right)d^\perp \quad (i\in \{1,\ldots,n\}), \quad \Delta d=(\Delta \theta)d^\perp-|\nabla \theta|^2d.
$$
In particular, $|\nabla d|^2=|\nabla \theta|^2$ and thus
$$
\partial_t d-\gamma\Delta d+(v\cdot \nabla)d-\gamma|\nabla d|^2d=\left(\partial_t \theta-\gamma\Delta \theta+v\cdot \nabla \theta\right)d^\perp.
$$
Moreover, from \eqref{00.70}, the control can be written $f=hd^\perp$, where $h$ is a scalar control.

For the coupling term in the momentum equation, since $\left|d^\perp\right|=1$, we have $\partial_{x_i} d\cdot \partial_{x_j} d=\partial_{x_i} \theta\partial_{x_j} \theta$ for $i,j\in \{1,\ldots,n\}$, that is $\nabla d\odot \nabla d=\nabla \theta\otimes \nabla \theta$. Thus, for every $i\in \{1,\ldots,n\}$,
$$
\left[\div \left(\nabla d\odot \nabla d\right)\right]_i=\sum_{j=1}^n \partial_{x_j}\left(\partial_{x_i} \theta\partial_{x_j} \theta\right)=\sum_{j=1}^n \partial_{x_j} \theta\partial_{x_i}\partial_{x_j} \theta+\Delta \theta\partial_{x_i} \theta=\frac{1}{2}\partial_{x_i}|\nabla \theta|^2+\Delta \theta\partial_{x_i} \theta,
$$
that is
$$
\div \left(\nabla d\odot \nabla d\right)=\frac{1}{2}\nabla |\nabla \theta|^2+\Delta \theta\nabla \theta.
$$
The first term is a gradient and we thus introduce the modified pressure $P:=p+\frac{1}{2}|\nabla \theta|^2$.

\subsection{The reduced system and the controllability problem}
Combining the above computations, we are led to consider the following coupled system for the fluid velocity $v$ and the scalar angular variable $\theta$:
\begin{equation}\label{00.85}
\left\{\begin{array}{ll}
\partial_t v-\Delta v+(v\cdot \nabla)v+\nabla P=-\Delta \theta\nabla \theta & \text{in} \ (0,T)\times \Omega,\\
\div v=0 & \text{in} \ (0,T)\times \Omega,\\
v=0 & \text{on} \ (0,T)\times \partial\Omega,\\
v(0,\cdot)=v^0 & \text{in} \ \Omega,
\end{array}\right.
\end{equation}
\begin{equation}\label{00.86}
\left\{\begin{array}{ll}
\partial_t \theta-\gamma\Delta \theta+v\cdot \nabla \theta=1_{\omega}h & \text{in} \ (0,T)\times \Omega,\\
\theta=0 & \text{on} \ (0,T)\times \partial\Omega,\\
\theta(0,\cdot)=\theta^0 & \text{in} \ \Omega.
\end{array}\right.
\end{equation}
Note that, with the change of unknown \eqref{00.72}, the constraint $|d|=1$ is automatically satisfied and the geometric nonlinearity $\gamma|\nabla d|^2d$ of the director equation disappears.
Our aim is to establish the local null controllability of \eqref{00.85}--\eqref{00.86} by means of a single scalar control $h$ acting only on the angular equation.

More precisely, our main result is the following one.
\begin{Theorem}\label{T01}
Let $r>n+2$. There exists $\delta>0$ such that for any $(v^0,\theta^0)\in W^{2-2/r,r}(\Omega)^n\times W^{2-2/r,r}(\Omega)$ satisfying
$$
\div v^0=0 \quad \text{in} \ \Omega, \quad v^0=0 \quad \text{and} \quad \theta^0=0 \quad \text{on} \ \partial\Omega,
\quad
\left\|v^0\right\|_{W^{2-2/r,r}(\Omega)^n}+\left\|\theta^0\right\|_{W^{2-2/r,r}(\Omega)}\leq \delta,
$$
there exist a scalar control $h\in L^r((0,T)\times \omega)$ and a solution
$$
(v,\theta)\in W^{1,r}(0,T;L^r(\Omega)^{n+1})\cap L^r(0,T;W^{2,r}(\Omega)^{n+1}), \quad P\in L^r(0,T;W^{1,r}(\Omega)),
$$
of \eqref{00.85}--\eqref{00.86} such that
\begin{equation}\label{00.87}
v(T,\cdot)=0, \quad \theta(T,\cdot)=0 \quad \text{in} \ \Omega.
\end{equation}
\end{Theorem}
From Theorem~\ref{T01}, we deduce the local exact controllability of the original system \eqref{00.68}--\eqref{00.69} to the equilibrium $(0,d^*)$.
\begin{Corollary}\label{C01}
Let $r>n+2$. There exists $\varepsilon>0$ such that for any $(v^0,d^0)\in W^{2-2/r,r}(\Omega)^n\times W^{2-2/r,r}(\Omega)^2$ satisfying
\begin{gather*}
\div v^0=0 \quad \text{and} \quad \left|d^0\right|=1 \quad \text{in} \ \Omega, \quad v^0=0 \quad \text{and} \quad d^0=d^* \quad \text{on} \ \partial\Omega,
\\
\left\|v^0\right\|_{W^{2-2/r,r}(\Omega)^n}+\left\|d^0-d^*\right\|_{W^{2-2/r,r}(\Omega)^2}\leq \varepsilon,
\end{gather*}
there exist a control $f\in L^r((0,T)\times \omega)^2$ and a solution
$$
(v,d)\in W^{1,r}(0,T;L^r(\Omega)^{n+2})\cap L^r(0,T;W^{2,r}(\Omega)^{n+2}), \quad p\in L^r(0,T;W^{1,r}(\Omega)),
$$
of \eqref{00.68}--\eqref{00.69} satisfying \eqref{00.71}.
\end{Corollary}
\begin{proof}
Assume that $(v^0,d^0)$ satisfies the above conditions and let us define $\theta^0$ by \eqref{00.75}. In view of \eqref{00.76}, choosing $\varepsilon>0$ sufficiently small ensures that
$$
\left\|v^0\right\|_{W^{2-2/r,r}(\Omega)^n}+\left\|\theta^0\right\|_{W^{2-2/r,r}(\Omega)}\leq \delta.
$$
From Theorem~\ref{T01}, we can find a control $h$ and a corresponding solution $(v,P,\theta)$ satisfying \eqref{00.87}.
We then define
$$
d:=(\cos \theta)d^*+(\sin \theta)\left(d^*\right)^\perp, \quad f:=hd^\perp, \quad p:=P-\frac{1}{2}|\nabla \theta|^2.
$$
The preceding computations show that $(v,p,d)$ satisfies \eqref{00.68}--\eqref{00.69} with the control $f$.
Since $r>n+2$, we have $\theta\in C^0([0,T];C^1(\overline{\Omega}))$ and thus $(v,d)$, $p$ and $f$ have the regularity stated above.
Finally, since $\theta(T,\cdot)=0$, it follows that $d(T,\cdot)=d^*$, and we thus obtain the desired controllability property \eqref{00.71}.
\end{proof}
Consequently, in the remainder of this work, we shall concentrate on the local null controllability of the reduced system \eqref{00.85}--\eqref{00.86}.
\subsection{Main ideas and related results}

We obtain the local null controllability of the system
\eqref{00.85}--\eqref{00.86}, which has $n+1$ scalar states, with a
single scalar control $h$ acting only on the equation of the angle
$\theta$. In particular, the fluid velocity $v$ is controlled only
through the coupling term $-\Delta\theta\nabla\theta$. Since this
term is quadratic, the linearized system around $0$ is not null
controllable as the fluid equation is then decoupled from the
equation of $\theta$. 

For the modeling of nematic liquid crystals, we refer, for instance,
to \cite{Stewart,Ball,HP} and, for planar configurations of the
director, to \cite{WM}. Let us recall that the director may depend
on the three space variables even if it takes its values in
$\mathbb{S}^1$. Among the works on the analysis of simplified
Ericksen--Leslie systems, let us mention \cite{Lin,LL,LLW}. For initial data close to an equilibrium, global strong solvability
and exponential convergence to an equilibrium are proved in
\cite{HNPS2016}. The case of a nematic liquid crystal interacting
with a rigid body is considered in \cite{BBHR2024}, where local
strong well-posedness and global strong well-posedness for initial
data close to constant equilibria are established. The long-time behavior of a penalized system
with time-dependent boundary data for the director and an external
force acting on the fluid is studied in \cite{GrasselliWu2013}.
We also refer to the survey \cite{LW} and the references therein.

There are comparatively few results on the controllability of liquid
crystal flows.
In \cite{Li2023}, the local exact controllability to trajectories is obtained for a simplified Ericksen--Leslie system and for its Ginzburg--Landau approximation, with distributed controls acting on both the fluid equation and the director equation.
A global null controllability result is also obtained there in dimension $2$, with other boundary conditions and with an additional magnetic field independent of the space variable.
In the present work, no control acts on the fluid equation.
Most of the works on the control of such systems deal
with optimal control problems. In particular, the optimal boundary
control of a two-dimensional flow by acting on the director is studied
in \cite{CRW} for a penalized system and in \cite{LWZZ} under the
constraint $|d|=1$. In \cite{QL}, an optimal distributed control problem is studied
for a two-dimensional simplified Ericksen--Leslie system, with the
control acting as a volume force in the momentum equation. Let us also mention \cite{Las} for the optimal control of
dissipative solutions of the Ericksen--Leslie system, \cite{SW} for
the Landau--de Gennes model and \cite{SSK} for the stabilization of
flow alignment under shear. 

For the equation of the director alone, that is, for the harmonic map heat flow, let us mention \cite{YL}, where the controllability to a constant state is studied by means of an external magnetic field. In \cite{CX}, global controllability results to harmonic maps
are obtained for the heat flow from the circle to a sphere, subject
to the corresponding topological restrictions.
The control of the harmonic map heat flow by forcing finitely many
Fourier modes is studied in \cite{MFH2026}. For maps from the disk
to the sphere, we refer to \cite{XiangDisk} for the influence of
boundary controls on blow-up.

Among similar control problems, let us mention the controllability
of two or three heat equations coupled by cubic terms, studied in
\cite{CGR10} and \cite{CG17} by means of the return method
(see \cite{Coron1992,Coron1996,Coron2007}). See also
\cite{guerrero2007null} for systems of two parabolic equations with
one control. In \cite{KLB} and \cite{KT}, the authors propose a
different approach for coupling terms that are odd powers, based on
a duality method similar to the Hilbert Uniqueness Method but in
reflexive Banach spaces. In \cite{TTW2026}, this approach is extended
to the Navier--Stokes system, with controls that are odd powers and
that have moreover a vanishing component. This yields in particular
the local null controllability of a Boussinesq type system in
dimension $2$, where the temperature acts on the fluid through an
odd power and where the control acts only on the temperature equation.

Here, we follow the same idea as in \cite{TTW2026} for the system
linearized around a reference trajectory. The angle is used as a
control for the fluid equation and the control is then deduced from
the equation of the angle (see the proof of Proposition~\ref{P06}).
However, it seems difficult to obtain controls of the form
$-\Delta\theta\nabla\theta$ with the methods of \cite{KLB}, \cite{KT}
and \cite{TTW2026}, and we thus use the return method, as in
\cite{CGR10} and \cite{CG17}.

Theorem~\ref{T01} is also related to the controllability results for
the Navier--Stokes system with a reduced number of scalar controls.
With a distributed control having a vanishing component, that is,
with $n-1$ scalar controls, the local null controllability is obtained
in \cite{fernandez2006some}, with a condition on the control domain,
and then in \cite{MR3020909} for an arbitrary control domain, after
the corresponding result of \cite{coron2009null} for the Stokes
system (see also \cite{CoronGuerrero2009} for the two-dimensional
torus, \cite{Guerrero2007} for coupled Stokes systems and
\cite{article1} for cascade systems). In dimension $3$, the local
null controllability is obtained in \cite{MR3279537} with a control
having two vanishing components, that is, with a single scalar
control. In that case, the linearized system around $0$ is not
necessarily null controllable, and the proof combines the return
method with an algebraic method.

In our case, the fluid velocity, which has $n$ components, is
controlled in dimensions $n=2$ and $n=3$ by means of a single
scalar function $\theta$. A key ingredient of our approach is
the choice of the time-dependent direction of the control in
the linearized fluid equation. More precisely, we construct a
reference trajectory for which the linearized coupling term
reduces, up to a gradient and in a suitable subdomain of the
control region, to a force of the form $-(x-c(t))\Delta z$,
where $z$ denotes the perturbation of the angle and $c$ is
the curve defined by \eqref{00.00}. In \cite{MR3279537}, the direction of the
control is fixed. Here, the direction $x-c(t)$ depends on
both time and space, and its time dependence plays a crucial
role in the controllability argument.

To explain this point, let $\varphi$ denote the velocity
associated with the adjoint Stokes system. The corresponding
scalar observation is given by $\Phi:=(x-c(t))\cdot \Delta \varphi$.
Since the pressure is harmonic and $\varphi$ is divergence-free,
successive applications of the backward heat operator
$\mathcal{L}^*:=-\partial_t-\Delta$ yield
$$
\left(\mathcal{L}^*\right)^k\Phi=(-1)^{k+1}c^{(k)}(t)\cdot \Delta \varphi \quad (k\in \{1,\ldots,n\}).
$$
Since the vectors $c'(t),\ldots,c^{(n)}(t)$ are linearly independent, this allows us to recover all the components of
$\Delta\varphi$ from a single scalar observation and its
successive images under $\mathcal{L}^*$. Combining this algebraic
property with a Carleman estimate and suitable weighted
regularity estimates, we establish an observability inequality
for the adjoint Stokes system and deduce, by duality, the null
controllability of the Stokes system with a sufficiently
regular scalar control.

The outline of the paper is as follows.
In Section~\ref{S06}, we construct the return trajectory and we write the system satisfied by the perturbation.
In Section~\ref{S01}, we prove a Carleman estimate with a scalar observation for the adjoint Stokes system and we deduce the null controllability of the Stokes system with controls of the form $-(x-c(t))\Delta z$.
Section~\ref{S05} is devoted to the null controllability of the linearized system: following the method of \cite{MR3023058}, we first control this system without source terms and we then consider source terms in weighted spaces.
In Section~\ref{S07}, we prove Theorem~\ref{T01} by a fixed-point argument.
Finally, in Section~\ref{S08}, we consider director fields with values in $\mathbb{S}^2$.
Along the same reference trajectory, the first angle is used to control the fluid, whereas the second one satisfies, at the linear level, an independent heat equation.
This yields the local exact controllability to $(0,d^*)$ with two scalar controls acting on the director (Theorem~\ref{T02} and Corollary~\ref{C02}).

\section{The return trajectory and the linearized system}\label{S06}
The linearized system of \eqref{00.85}--\eqref{00.86} around the null solution is not controllable: since the coupling terms $\Delta \theta\nabla \theta$ and $v\cdot \nabla \theta$ are quadratic, the equation of $v$ is then decoupled from the equation of $\theta$.
We thus use the return method introduced by Coron (see \cite{Coron1992}, \cite{Coron1996} and \cite[Chapter 6]{Coron2007}): we construct a particular solution $\left(0,\overline{P},\overline{\theta}\right)$ of \eqref{00.85}--\eqref{00.86}, going from $0$ to $0$, such that the linearized system around this solution is null controllable.

\subsection{The return trajectory}
We fix $x_0\in \omega$ and $\rho>0$ such that $\overline{B(x_0,4\rho)}\subset \omega$, and we set
$$
\omega_1:=B(x_0,\rho), \quad \kappa:=\rho e^{-T}.
$$
We consider the curve
\begin{equation}\label{00.00}
c(t):=x_0+\kappa\begin{bmatrix} t\\ t^2/2\end{bmatrix} \quad \text{if} \ n=2,
\quad
c(t):=x_0+\kappa\begin{bmatrix} t\\ t^2/2\\ t^3/6\end{bmatrix} \quad \text{if} \ n=3,
\end{equation}
so that
\begin{equation}\label{00.88}
\left|c(t)-x_0\right|\leq \rho \quad (t\in [0,T]).
\end{equation}
We also consider two functions $\psi\in C^\infty([0,\infty))$ and $\beta\in C^\infty([0,T];[0,1])$ such that
\begin{equation}\label{00.89}
\begin{array}{ll}
\psi(\sigma)=\dfrac{\sigma}{2} \quad \text{if} \ \sigma\leq 4\rho^2, & \psi(\sigma)=0 \quad \text{if} \ \sigma\geq 9\rho^2,\\
\beta(t)=1 \quad \text{if} \ t\in \left[\dfrac{T}{3},\dfrac{2T}{3}\right], & \beta(t)=0 \quad \text{if} \ t\in \left[0,\dfrac{T}{6}\right]\cup\left[\dfrac{5T}{6},T\right],
\end{array}
\end{equation}
and we define the smooth functions $\overline{\theta}$, $\overline{h}$ and $\overline{P}$ as follows: for $(t,x)\in [0,T]\times \overline{\Omega}$,
\begin{equation}\label{00.90}
\overline{\theta}(t,x):=\beta(t)\psi\left(\left|x-c(t)\right|^2\right),
\quad
\overline{h}:=\partial_t \overline{\theta}-\gamma\Delta \overline{\theta},
\end{equation}
\begin{equation}\label{00.91}
\overline{P}(t,x):=\beta(t)^2\int_{|x-c(t)|^2}^\infty \psi'(\sigma)\left(4\sigma\psi''(\sigma)+2n\psi'(\sigma)\right) \,d\sigma-\overline{P}_\Omega(t),
\end{equation}
where $\overline{P}_\Omega(t)$ is the constant such that $\int_\Omega \overline{P}(t,x) \,dx=0$.

From \eqref{00.88} and \eqref{00.89}, the supports of $\overline{\theta}$ and of $\overline{h}$ are included in $[T/6,5T/6]\times \overline{B(x_0,4\rho)}$. In particular,
$$
\overline{h}=1_{\omega}\overline{h}, \quad \overline{\theta}(0,\cdot)=\overline{\theta}(T,\cdot)=0.
$$
Moreover, the form of $\overline{\theta}$ is chosen so that the coupling term in \eqref{00.85} is a gradient: for $(t,x)\in [0,T]\times \overline{\Omega}$,
$$
\nabla \overline{\theta}(t,x)=2\beta(t)\psi'\left(|x-c(t)|^2\right)(x-c(t)),
$$
$$
\Delta \overline{\theta}(t,x)=\beta(t)\left(4|x-c(t)|^2\psi''\left(|x-c(t)|^2\right)+2n\psi'\left(|x-c(t)|^2\right)\right),
$$
and thus, from \eqref{00.91}, $\nabla \overline{P}=-\Delta \overline{\theta}\nabla \overline{\theta}$.
Consequently, $\left(0,\overline{P},\overline{\theta}\right)$ is a solution of \eqref{00.85}--\eqref{00.86} with $v^0=0$, $\theta^0=0$ and $h=\overline{h}$, and it satisfies \eqref{00.87}.
Finally, for $x\in \omega_1$, \eqref{00.88} yields $|x-c(t)|<2\rho$ and thus, for any $(t,x)\in [T/3,2T/3]\times \omega_1$,
\begin{equation}\label{00.92}
\overline{\theta}(t,x)=\frac{1}{2}\left|x-c(t)\right|^2, \quad \nabla \overline{\theta}(t,x)=x-c(t), \quad \Delta \overline{\theta}(t,x)=n.
\end{equation}

\subsection{The system satisfied by the perturbation}
Now, we consider the change of unknowns
\begin{equation}\label{00.93}
\theta=\overline{\theta}+z, \quad P=\overline{P}+q, \quad h=\overline{h}+g+v\cdot \nabla \overline{\theta},
\end{equation}
where $q$ is the new pressure and $g$ is the new control. Since $\nabla \overline{P}=-\Delta \overline{\theta}\nabla \overline{\theta}$ and $\left(\overline{h}+v\cdot \nabla \overline{\theta}\right)1_{\omega}=\overline{h}+v\cdot \nabla \overline{\theta}$, $(v,P,\theta)$ is a solution of \eqref{00.85}--\eqref{00.86} with the control $h$ if and only if $(v,q,z)$ is a solution of the following system with the control $g$:
\begin{equation}\label{00.94}
\left\{\begin{array}{ll}
\partial_t v-\Delta v+\nabla q=-\left(\Delta z\nabla \overline{\theta}+\Delta \overline{\theta}\nabla z\right)+N^{(1)}(v,z) & \text{in} \ (0,T)\times \Omega,\\
\div v=0 & \text{in} \ (0,T)\times \Omega,\\
v=0 & \text{on} \ (0,T)\times \partial\Omega,\\
v(0,\cdot)=v^0 & \text{in} \ \Omega,
\end{array}\right.
\end{equation}
\begin{equation}\label{00.95}
\left\{\begin{array}{ll}
\partial_t z-\gamma\Delta z=1_{\omega}g+N^{(2)}(v,z) & \text{in} \ (0,T)\times \Omega,\\
z=0 & \text{on} \ (0,T)\times \partial\Omega,\\
z(0,\cdot)=\theta^0 & \text{in} \ \Omega,
\end{array}\right.
\end{equation}
where
\begin{equation}\label{00.96}
N^{(1)}(v,z):=-(v\cdot \nabla)v-\Delta z\nabla z,
\quad
N^{(2)}(v,z):=-v\cdot \nabla z.
\end{equation}
Moreover, since $\overline{\theta}(T,\cdot)=0$, the condition \eqref{00.87} is equivalent to $v(T,\cdot)=0$ and $z(T,\cdot)=0$.

\subsection{The linear system with source terms}
We recall that $r>n+2$.
For a nonempty interval $I:=(t_0,t_1)\subset (0,T)$, we consider the linear system
\begin{equation}\label{00.44}
\left\{\begin{array}{ll}
\partial_t v-\Delta v+\nabla q=-\left(\Delta z\nabla \overline{\theta}+\Delta \overline{\theta}\nabla z\right)+F^{(1)} & \text{in} \ I\times \Omega,\\
\div v=0 & \text{in} \ I\times \Omega,\\
v=0 & \text{on} \ I\times \partial\Omega,\\
v(t_0,\cdot)=v^0 & \text{in} \ \Omega,
\end{array}\right.
\end{equation}
\begin{equation}\label{00.58}
\left\{\begin{array}{ll}
\partial_t z-\gamma\Delta z=1_{\omega}g+F^{(2)} & \text{in} \ I\times \Omega,\\
z=0 & \text{on} \ I\times \partial\Omega,\\
z(t_0,\cdot)=z^0 & \text{in} \ \Omega,
\end{array}\right.
\end{equation}
where $g$ is the control and where $F:=\left(F^{(1)},F^{(2)}\right)$ is a source term.
If $F=0$, this is the linearized system associated with \eqref{00.94}--\eqref{00.95}.
For an open interval $I\subset (0,T)$, we set
$$
\mathbb{X}_r(I):=W^{1,r}(I;L^r(\Omega))\cap L^r(I;W^{2,r}(\Omega)),
\quad
W^{1,r}_\sharp(\Omega):=\left\{q\in W^{1,r}(\Omega) \ : \ \int_\Omega q \,dx=0\right\},
$$
$$
\mathcal{V}_r:=\left\{v\in W^{2-2/r,r}(\Omega)^n \ : \ \div v=0 \ \text{in} \ \Omega, \quad v=0 \ \text{on} \ \partial\Omega\right\},
\quad
\mathcal{Z}_r:=\left\{z\in W^{2-2/r,r}(\Omega) \ : \ z=0 \ \text{on} \ \partial\Omega\right\}.
$$
We have $\mathbb{X}_r(I)\subset C^0(\overline{I};W^{2-2/r,r}(\Omega))$ and we endow $\mathbb{X}_r(I)$ with the norm
\begin{equation}\label{00.59}
\left\|z\right\|_{\mathbb{X}_r(I)}:=\left\|z\right\|_{W^{1,r}(I;L^r(\Omega))}+\left\|z\right\|_{L^r(I;W^{2,r}(\Omega))}+\left\|z\right\|_{L^\infty(I;W^{2-2/r,r}(\Omega))}.
\end{equation}
\begin{Lemma}\label{L03}
There exists $C_0>0$ such that for any nonempty interval $I:=(t_0,t_1)\subset (0,T)$, for any $(v^0,z^0)\in \mathcal{V}_r\times \mathcal{Z}_r$, $F\in L^r(I;L^r(\Omega)^{n+1})$ and $g\in L^r(I\times \omega)$,
the system \eqref{00.44}--\eqref{00.58} admits a unique solution $(v,q,z)\in \mathbb{X}_r(I)^n\times L^r(I;W^{1,r}_\sharp(\Omega))\times \mathbb{X}_r(I)$ and
\begin{equation}\label{00.60}
\left\|(v,z)\right\|_{\mathbb{X}_r(I)^{n+1}}+\left\|q\right\|_{L^r(I;W^{1,r}(\Omega))}
\leq C_0\left(\left\|(v^0,z^0)\right\|_{W^{2-2/r,r}(\Omega)^{n+1}}+\left\|F\right\|_{L^r(I;L^r(\Omega)^{n+1})}+\left\|g\right\|_{L^r(I\times \omega)}\right).
\end{equation}
\end{Lemma}
\begin{proof}
We note that 
$$
\mathcal{Z}_r=\left(L^r(\Omega),W^{2,r}(\Omega)\cap W^{1,r}_0(\Omega)\right)_{1-1/r,r}
$$ 
and using the maximal $L^r$-regularity property for the heat equation (see, for instance, \cite{MR2006641}), we deduce that
\eqref{00.58} with $I=(0,T)$ admits a unique solution $z\in \mathbb{X}_r((0,T))$, with
$$
\left\|z\right\|_{\mathbb{X}_r((0,T))}\leq C\left(\left\|z^0\right\|_{W^{2-2/r,r}(\Omega)}+\left\|F^{(2)}\right\|_{L^r(0,T;L^r(\Omega))}+\left\|g\right\|_{L^r((0,T)\times \omega)}\right).
$$
In the general case, using a translation in time, we can assume $t_0=0$, and then it is sufficient to extend $F^{(2)}$ and $g$ by 0 outside $I$ to obtain the same property with $(0,T)$ replaced by $I$ 
(and thus with a constant $C$ independent of $I$).
Then, since $\overline{\theta}$ is smooth, we have
$$
\left\|\Delta z\nabla \overline{\theta}+\Delta \overline{\theta}\nabla z\right\|_{L^r(I;L^r(\Omega)^n)}\leq C\left\|z\right\|_{\mathbb{X}_r(I)}.
$$
For the Stokes system, we set
$$
L^r_\sigma(\Omega):=\left\{\varphi\in L^r(\Omega)^n \ : \ \div \varphi=0 \ \text{in} \ \Omega, \quad \varphi\cdot \nu=0 \ \text{on} \ \partial\Omega\right\},
$$
where $\nu$ is the unit outward normal to $\partial\Omega$,
and we denote by $\mathbb{P} : L^r(\Omega)^n\to L^r_\sigma(\Omega)$ the Helmholtz projection, and by
\begin{equation}\label{01.24}
\mathcal{D}(A_r):=W^{2,r}(\Omega)^n\cap W^{1,r}_0(\Omega)^n\cap L^r_\sigma(\Omega),
\quad
A_r:=-\mathbb{P}\Delta,
\end{equation}
the Stokes operator in $L^r_\sigma(\Omega)$. We have (see \cite{Amann2000}) $\mathcal{V}_r=\left(L^r_\sigma(\Omega),\mathcal{D}(A_r)\right)_{1-1/r,r}$.
We can thus apply the maximal $L^r$-regularity property of the Stokes operator (see \cite{MR171094, MR786549, MR2602914})
to obtain \eqref{00.60}. Finally, the pressure $q$ is estimated by using the Poincaré--Wirtinger inequality.
\end{proof}

\section{Control of the Stokes system through the director field}\label{S01}
In this section, we prove that the Stokes system is null controllable with controls of the form $-(x-c(t))\Delta z$, where $z$ is a scalar function supported in $\omega_1$ (Proposition~\ref{P04}).
The proof relies on a Carleman estimate for the adjoint system with a scalar observation (Proposition~\ref{P02}).

\subsection{Statement of the result}
We recall that $x_0$, $\rho$, $\omega_1=B(x_0,\rho)$ and the curve $c$ are defined in Section~\ref{S06}, and we set
$$
\omega_0:=B(x_0,\rho/2).
$$
We consider $A=A_2$ the Stokes operator in $L^2_\sigma(\Omega)$ defined by \eqref{01.24}.
It is a positive self-adjoint operator in $L^2_\sigma(\Omega)$ and, using classical regularity results for the Stokes system, for any integer $j\geq 2$, there exists $C>0$ such that
\begin{equation}\label{00.01}
\left\|\varphi\right\|_{H^j(\Omega)^n}\leq C\left\|A^{j/2}\varphi\right\|_{L^2(\Omega)^n} \quad \left(\varphi\in \mathcal{D}(A^{j/2})\right).
\end{equation}
For a nonempty interval $I:=(t_0,t_1)\subset (0,T)$, of length $|I|:=t_1-t_0$, we consider the Hilbert space
\begin{equation}\label{00.45}
\mathbb{U}_{I}:=H^2_0(I;H^4_0(\omega_1)), \quad \left\|z\right\|_{\mathbb{U}_{I}}^2:=\sum_{i=0}^2 \left\|\partial_t^i z\right\|_{L^2(I;H^4(\omega_1))}^2.
\end{equation}
We consider the Stokes system with controls of the form $-(x-c(t))\Delta z$:
\begin{equation}\label{00.46}
\left\{\begin{array}{ll}
\partial_t v-\Delta v+\nabla p=-(x-c(t))\Delta z & \text{in} \ I\times \Omega,\\
\div v=0 & \text{in} \ I\times \Omega,\\
v=0 & \text{on} \ I\times \partial\Omega,\\
v(t_0,\cdot)=v^0 & \text{in} \ \Omega.
\end{array}\right.
\end{equation}
For $v^0\in L^2_\sigma(\Omega)$ and $z\in \mathbb{U}_I$, we consider mild solutions of \eqref{00.46}, that is
$v\in C^0([t_0,t_1];L^2_\sigma(\Omega))$ satisfying
\begin{equation}\label{01.25}
v(t,\cdot):=e^{-(t-t_0)A}v^0-\int_{t_0}^t e^{-(t-s)A}\mathbb{P}\left[(x-c(s))\Delta z(s,\cdot)\right] \,ds \quad (t\in [t_0,t_1]),
\end{equation}
where $\left(e^{-tA}\right)_{t\geq 0}$ is the semigroup generated by $-A$ in $L^2_\sigma(\Omega)$.
The main result is the following:
\begin{Proposition}\label{P04}
There exists $C>0$ such that for any nonempty interval $I:=(t_0,t_1)\subset (0,T)$, there exists
\begin{equation}\label{00.48}
\mathcal{K}^{\mathrm{S}}_{I}\in \mathcal{L}\left(L^2_\sigma(\Omega),\mathbb{U}_I\right)
\quad \text{with} \quad
\left\|\mathcal{K}^{\mathrm{S}}_{I}\right\|_{\mathcal{L}\left(L^2_\sigma(\Omega),\mathbb{U}_I\right)}\leq Ce^{C/|I|^3},
\end{equation}
such that for any $v^0\in L^2_\sigma(\Omega)$, the solution $v$ of \eqref{00.46} with $z:=\mathcal{K}^{\mathrm{S}}_{I}v^0$ satisfies $v(t_1,\cdot)=0$.
\end{Proposition}

\subsection{The control operator and the adjoint system}\label{S02}
Let $I:=(t_0,t_1)$ be a nonempty interval included in $(0,T)$. To prove Proposition~\ref{P04}, we use a translation in time and we work in the interval $(0,\tau)$, with
\begin{equation}\label{00.02}
\tau:=t_1-t_0, \quad \widetilde{c}(t):=c(t_0+t) \quad (t\in [0,\tau]), \quad \mathbb{U}:=\mathbb{U}_{(0,\tau)}.
\end{equation}
With this translation, the system \eqref{00.46} takes the form
\begin{equation}\label{00.04}
\left\{\begin{array}{ll}
\partial_t v-\Delta v+\nabla p=-(x-\widetilde{c}(t))\Delta z & \text{in} \ (0,\tau)\times \Omega,\\
\div v=0 & \text{in} \ (0,\tau)\times \Omega,\\
v=0 & \text{on} \ (0,\tau)\times \partial\Omega,\\
v(0,\cdot)=v^0 & \text{in} \ \Omega,
\end{array}\right.
\end{equation}
with $z\in \mathbb{U}$. We consider the operator $\Lambda\in \mathcal{L}\left(\mathbb{U},L^2_\sigma(\Omega)\right)$ defined by
\begin{equation}\label{00.06}
\Lambda z:=-\int_0^{\tau} e^{-(\tau-t)A}\mathbb{P}\left[(x-\widetilde{c}(t))\Delta z(t,\cdot)\right] \,dt,
\end{equation}
so that, from \eqref{01.25}, for $v^0\in L^2_\sigma(\Omega)$ and $z\in \mathbb{U}$, the solution of \eqref{00.04} satisfies
\begin{equation}\label{00.07}
v(\tau,\cdot)=e^{-\tau A}v^0+\Lambda z.
\end{equation}
For $\varphi^\tau\in L^2_\sigma(\Omega)$, the function $\varphi(t):=e^{-(\tau-t)A}\varphi^\tau$ is the solution of the adjoint system
\begin{equation}\label{00.08}
\left\{\begin{array}{ll}
-\partial_t \varphi-\Delta \varphi+\nabla \pi=0 & \text{in} \ (0,\tau)\times \Omega,\\
\div \varphi=0 & \text{in} \ (0,\tau)\times \Omega,\\
\varphi=0 & \text{on} \ (0,\tau)\times \partial\Omega,\\
\varphi(\tau,\cdot)=\varphi^\tau & \text{in} \ \Omega.
\end{array}\right.
\end{equation}
The adjoint $\Lambda^*\in \mathcal{L}\left(L^2_\sigma(\Omega),\mathbb{U}\right)$ of $\Lambda$ satisfies, for any $\varphi^\tau\in L^2_\sigma(\Omega)$ and $z\in \mathbb{U}$,
\begin{equation}\label{00.09}
\left(\Lambda^*\varphi^\tau,z\right)_{\mathbb{U}}=\left(\varphi^\tau,\Lambda z\right)_{L^2(\Omega)^n}=-\int_0^{\tau}\int_{\omega_1} \left((x-\widetilde{c}(t))\cdot \varphi\right)\Delta z \,dx\,dt.
\end{equation}
If $\varphi$ is smooth, since $\div \varphi=0$, we have $\Delta\left((x-\widetilde{c}(t))\cdot \varphi\right)=(x-\widetilde{c}(t))\cdot \Delta \varphi+2\div \varphi=(x-\widetilde{c}(t))\cdot \Delta \varphi$, and an integration by parts in \eqref{00.09} yields
\begin{equation}\label{00.10}
\left(\Lambda^*\varphi^\tau,z\right)_{\mathbb{U}}=-\int_0^{\tau}\int_{\omega_1} \Phi z \,dx\,dt \quad \left(z\in \mathbb{U}\right),
\quad \text{where} \quad \Phi:=(x-\widetilde{c}(t))\cdot \Delta \varphi.
\end{equation}

\subsection{Carleman weights and auxiliary estimates}
First, we define the weight functions used in the Carleman estimate
(see \cite{fursikov1996controllability}, \cite{guerrero2007null}, \cite{Guerrero2007}, etc.). 
Let $\eta^0\in C^2(\overline{\Omega})$ be such that (see \cite{fursikov1996controllability}, \cite[Theorem 9.4.3, p.299]{MR2502023}),
$$
\eta^0>0 \ \text{in} \ \Omega, \quad \eta^0=0 \ \text{on} \ \partial\Omega, \quad \max_{\overline{\Omega}} \eta^0=1, \quad \nabla \eta^0\neq 0 \ \text{in} \ \overline{\Omega}\setminus B(x_0,\rho/4).
$$
Then, we define the following functions: for $(t,x)\in (0,\tau)\times \overline{\Omega}$,
$$
\alpha(t,x):=\frac{e^{\lambda(12+\eta^0(x))}-e^{14\lambda}}{t^3(\tau-t)^3}, \quad \xi(t,x):=\frac{e^{\lambda(12+\eta^0(x))}}{t^3(\tau-t)^3},
$$
$$
\alpha_{\sharp}(t):=\min_{x\in \overline{\Omega}} \alpha(t,x)=\frac{e^{12\lambda}-e^{14\lambda}}{t^3(\tau-t)^3}, \quad
\xi_{\sharp}(t):=\min_{x\in \overline{\Omega}} \xi(t,x)=\frac{e^{12\lambda}}{t^3(\tau-t)^3},
$$
$$
\alpha_{\flat}(t):=\max_{x\in \overline{\Omega}} \alpha(t,x)=\frac{e^{13\lambda}-e^{14\lambda}}{t^3(\tau-t)^3}, \quad
\xi_{\flat}(t):=\max_{x\in \overline{\Omega}} \xi(t,x)=\frac{e^{13\lambda}}{t^3(\tau-t)^3},
$$
where $\lambda\geq 1$. 

In what follows, we take $s\geq s_0(\tau^3+\tau^6)$, where $s_0\geq 1$ is a constant that may change from line to line, but always in an increasing way.
We use the notation $X\lesssim Y$ if there exists a constant $C>0$, that may depend on $\lambda$ and $T$ but not on $t_0$, $\tau$, $s$, $s_0$ and $\varphi^\tau$, such that $X\leq CY$.
If we want to emphasize the dependence on a quantity $k$, we write $X\lesssim_k Y$.

Note that
\begin{equation}\label{00.11}
s\xi_{\sharp}\geq s_0 \quad \text{in} \ (0,\tau).
\end{equation}
We have also the following relations: for any $k\geq 1$,
\begin{equation}\label{00.12}
s\left|\partial_t^k \alpha_{\sharp}\right|+s\left|\partial_t^k \alpha_{\flat}\right|+s\left|\partial_t^k \xi_{\sharp}\right|+s\left|\partial_t^k \xi_{\flat}\right|\lesssim_k s_0^{-k/3}(s\xi_{\sharp})^{1+k/3} \quad \text{in} \ (0,\tau).
\end{equation}
For any integer $i\geq 0$,
\begin{equation}\label{00.13}
\left|\partial_t^i\left(e^{2s\alpha_{\flat}}(s\xi_{\flat})^3\right)\right|\lesssim_i e^{2s\alpha_{\flat}}(s\xi_{\sharp})^{3+4i/3} \quad \text{in} \ (0,\tau).
\end{equation}

We have the following Carleman estimate for the heat equation (see \cite{MR2224822}):
\begin{Lemma}\label{L01}
There exist $\lambda\geq 1$, $s_0\geq 1$ and $C>0$ such that for any $\tau>0$, for any $s\geq s_0(\tau^3+\tau^6)$ and for any $u\in C^2([0,\tau]\times \overline{\Omega})$,
\begin{multline}\label{00.14}
\int_0^\tau\int_\Omega e^{2s\alpha}\left((s\xi)^3|u|^2+s\xi|\nabla u|^2\right) \,dx\,dt
\leq C\Bigg(\int_0^\tau\int_\Omega e^{2s\alpha}\left|\partial_t u+\Delta u\right|^2 \,dx\,dt
\\
+\int_0^\tau\int_{\partial\Omega} e^{2s\alpha_{\sharp}}s\xi_{\sharp}\left|\partial_\nu u\right|^2 \,d\gamma\,dt
+\int_0^\tau\int_{\omega_0} e^{2s\alpha}(s\xi)^3|u|^2 \,dx\,dt\Bigg).
\end{multline}
\end{Lemma}
In what follows, $\lambda$ is fixed by Lemma~\ref{L01}.
We have the following technical result:
\begin{Lemma}\label{L02}
Let $b\in \mathbb{R}$. For any integer $k\geq 0$ and for any $\varphi^\tau\in \bigcap_{j\geq 0} \mathcal{D}(A^j)$,
the function $\varphi(t):=e^{-(\tau-t)A}\varphi^\tau$ satisfies
\begin{equation}\label{00.15}
\left\|e^{s\alpha_{\sharp}}(s\xi_{\sharp})^{b}A^{k+1}\varphi\right\|_{L^2(0,\tau;L^2(\Omega)^n)}\lesssim_b s_0^{-1/3}\left\|e^{s\alpha_{\sharp}}(s\xi_{\sharp})^{b+4/3}A^{k}\varphi\right\|_{L^2(0,\tau;L^2(\Omega)^n)}.
\end{equation}
\end{Lemma}
\begin{proof}[Proof of Lemma~\ref{L02}]
We set $w:=e^{s\alpha_{\sharp}}(s\xi_{\sharp})^{b}A^{k}\varphi$ in $(0,\tau)$. We have
$$
\partial_t w-Aw=\partial_t\left(e^{s\alpha_{\sharp}}(s\xi_{\sharp})^{b}\right)A^{k}\varphi \quad \text{in} \ (0,\tau).
$$
Taking the inner product of the above relation with $Aw$, integrating in $(0,\tau)$ and using the decay of the weight at both endpoints yields
$$
\left\|Aw\right\|_{L^2(0,\tau;L^2(\Omega)^n)}\leq \left\|\partial_t\left(e^{s\alpha_{\sharp}}(s\xi_{\sharp})^{b}\right)A^{k}\varphi\right\|_{L^2(0,\tau;L^2(\Omega)^n)}.
$$
On the other hand, from \eqref{00.12}, we have
$$
\left|\partial_t\left(e^{s\alpha_{\sharp}}(s\xi_{\sharp})^{b}\right)\right|
\lesssim_b s_0^{-1/3}e^{s\alpha_{\sharp}}(s\xi_{\sharp})^{b+4/3} \quad \text{in} \ (0,\tau),
$$
and the two above relations imply the result.
\end{proof}

\subsection{A Carleman estimate with a scalar observation}\label{S03}
We recall that $I=(t_0,t_1)$ is a nonempty interval included in $(0,T)$, and that $\tau$, $\widetilde{c}$ and $\mathbb{U}$ are defined by \eqref{00.02}.
\begin{Proposition}\label{P02}
There exist $s_0\geq 1$ and $C>0$, independent of $I$, such that for any $s\geq s_0(\tau^3+\tau^6)$ and for any $\varphi^\tau\in L^2_\sigma(\Omega)$,
the function $\varphi(t):=e^{-(\tau-t)A}\varphi^\tau$ satisfies
\begin{equation}\label{00.16}
\int_0^\tau\int_\Omega e^{2s\alpha}(s\xi)^3|\Delta \varphi|^2 \,dx\,dt\leq C\left\|\Lambda^*\varphi^\tau\right\|_{\mathbb{U}}^2.
\end{equation}
\end{Proposition}
\begin{proof}
We can use a density argument and assume that $\varphi^\tau\in \bigcap_{k\geq 0} \mathcal{D}(A^k)$, and thus that $\varphi\in C^\infty([0,\tau]\times \overline{\Omega})^n$.
We set
$$
\mathcal{L}:=\partial_t-\Delta, \quad \mathcal{L}^*:=-\partial_t-\Delta.
$$
Taking the divergence of the first equation of \eqref{00.08}, we find $\Delta \pi=0$ and thus, applying the Laplace operator to this equation,
\begin{equation}\label{00.17}
-\partial_t \Delta \varphi-\Delta \Delta \varphi=0, \quad \div \Delta \varphi=0 \quad \text{in} \ (0,\tau)\times \Omega.
\end{equation}
We can thus apply \eqref{00.14}:
\begin{equation}\label{00.18}
\int_0^\tau\int_\Omega e^{2s\alpha}(s\xi)^3|\Delta \varphi|^2 \,dx\,dt
\lesssim \int_0^\tau\int_{\partial\Omega} e^{2s\alpha_{\sharp}}s\xi_{\sharp}\left|\partial_\nu \Delta \varphi\right|^2 \,d\gamma\,dt
+\int_0^\tau\int_{\omega_0} e^{2s\alpha}(s\xi)^3|\Delta \varphi|^2 \,dx\,dt.
\end{equation}
We estimate the boundary term as follows: 
$$
\left\|\partial_\nu \Delta \varphi\right\|_{L^2(\partial\Omega)^n}^2\lesssim \left\|\varphi\right\|_{H^3(\Omega)^n}\left\|\varphi\right\|_{H^4(\Omega)^n}\lesssim \left\|A^{3/2}\varphi\right\|_{L^2(\Omega)^n}\left\|A^{2}\varphi\right\|_{L^2(\Omega)^n}
\leq \left\|A\varphi\right\|_{L^2(\Omega)^n}^{1/2}\left\|A^{2}\varphi\right\|_{L^2(\Omega)^n}^{3/2}.
$$
Here, the last inequality follows from $\left\|A^{3/2}\varphi\right\|_{L^2(\Omega)^n}^2=\left(A\varphi,A^{2}\varphi\right)_{L^2(\Omega)^n}$.
Combining the above inequality with the Hölder inequality and with Lemma~\ref{L02} for $k=1$ and $b=1/6$, we deduce that
\begin{multline}\label{00.19}
\int_0^\tau\int_{\partial\Omega} e^{2s\alpha_{\sharp}}s\xi_{\sharp}\left|\partial_\nu \Delta \varphi\right|^2 \,d\gamma\,dt
\lesssim \left\|e^{s\alpha_{\sharp}}(s\xi_{\sharp})^{3/2}A\varphi\right\|_{L^2(0,\tau;L^2(\Omega)^n)}^{1/2}\left\|e^{s\alpha_{\sharp}}(s\xi_{\sharp})^{1/6}A^{2}\varphi\right\|_{L^2(0,\tau;L^2(\Omega)^n)}^{3/2}
\\
\lesssim s_0^{-1/2}\left\|e^{s\alpha_{\sharp}}(s\xi_{\sharp})^{3/2}A\varphi\right\|_{L^2(0,\tau;L^2(\Omega)^n)}^2
\leq s_0^{-1/2}\int_0^\tau\int_\Omega e^{2s\alpha}(s\xi)^3|\Delta \varphi|^2 \,dx\,dt.
\end{multline}
Consequently, taking $s_0$ large enough, the boundary term in \eqref{00.18} is absorbed by the left-hand side:
\begin{equation}\label{00.20}
\int_0^\tau\int_\Omega e^{2s\alpha}(s\xi)^3|\Delta \varphi|^2 \,dx\,dt
\lesssim \int_0^\tau\int_{\omega_0} e^{2s\alpha}(s\xi)^3|\Delta \varphi|^2 \,dx\,dt.
\end{equation}
From \eqref{00.17}, we have $\mathcal{L}^*\Delta \varphi=0$ and $\div \Delta \varphi=0$. Thus,
$\Phi=(x-\widetilde{c}(t))\cdot \Delta \varphi$ satisfies
$$
\mathcal{L}^*\Phi=\widetilde{c}'(t)\cdot \Delta \varphi, \quad \left(\mathcal{L}^*\right)^2\Phi=-\widetilde{c}''(t)\cdot \Delta \varphi, \quad \left(\mathcal{L}^*\right)^3\Phi=\widetilde{c}'''(t)\cdot \Delta \varphi.
$$
Using \eqref{00.00} and \eqref{00.02}, these relations read, for $n=2$,
$$
\mathcal{L}^*\Phi=\kappa\left(\Delta \varphi_1+(t_0+t)\Delta \varphi_2\right),
\quad
\left(\mathcal{L}^*\right)^2\Phi=-\kappa\Delta \varphi_2,
$$
and, for $n=3$,
$$
\mathcal{L}^*\Phi=\kappa\left(\Delta \varphi_1+(t_0+t)\Delta \varphi_2+\frac{(t_0+t)^2}{2}\Delta \varphi_3\right),
\quad
\left(\mathcal{L}^*\right)^2\Phi=-\kappa\left(\Delta \varphi_2+(t_0+t)\Delta \varphi_3\right),
\quad
\left(\mathcal{L}^*\right)^3\Phi=\kappa\Delta \varphi_3.
$$
In particular, for $n=2$,
\begin{equation}\label{00.21}
\kappa\Delta \varphi_1=\mathcal{L}^*\Phi+(t_0+t)\left(\mathcal{L}^*\right)^2\Phi,
\quad
\kappa\Delta \varphi_2=-\left(\mathcal{L}^*\right)^2\Phi,
\end{equation}
and for $n=3$
\begin{equation}\label{00.22}
\kappa\Delta \varphi_1=\mathcal{L}^*\Phi+(t_0+t)\left(\mathcal{L}^*\right)^2\Phi+\frac{(t_0+t)^2}{2}\left(\mathcal{L}^*\right)^3\Phi,
\quad
\kappa\Delta \varphi_2=-\left(\mathcal{L}^*\right)^2\Phi-(t_0+t)\left(\mathcal{L}^*\right)^3\Phi,
\quad
\kappa\Delta \varphi_3=\left(\mathcal{L}^*\right)^3\Phi.
\end{equation}

Let $\chi\in C^\infty_c(\omega_1)$ be such that $0\leq \chi\leq 1$ and $\chi=1$ in $\omega_0$.
We deduce from \eqref{00.20} that
\begin{equation}\label{00.23}
\int_0^\tau\int_\Omega e^{2s\alpha}(s\xi)^3|\Delta \varphi|^2 \,dx\,dt\lesssim \int_0^\tau\int_{\omega_1} e^{2s\alpha_{\flat}}(s\xi_{\flat})^3\chi|\Delta \varphi|^2 \,dx\,dt.
\end{equation}
From \eqref{00.21} and \eqref{00.22}, we have
\begin{equation}\label{00.24}
\int_0^\tau\int_{\omega_1} e^{2s\alpha_{\flat}}(s\xi_{\flat})^3\chi|\Delta \varphi|^2 \,dx\,dt=\int_0^\tau\int_{\omega_1} \Phi\zeta \,dx\,dt,
\end{equation}
where
\begin{equation}\label{00.25}
\zeta:=\frac{1}{\kappa}\left[\mathcal{L}\left(e^{2s\alpha_{\flat}}(s\xi_{\flat})^3\chi\Delta \varphi_1\right)
+\mathcal{L}^2\left(e^{2s\alpha_{\flat}}(s\xi_{\flat})^3\chi\left((t_0+t)\Delta \varphi_1-\Delta \varphi_2\right)\right)\right] \quad (n=2)
\end{equation}
and
\begin{multline}\label{00.26}
\zeta:=\frac{1}{\kappa}\Bigg[\mathcal{L}\left(e^{2s\alpha_{\flat}}(s\xi_{\flat})^3\chi\Delta \varphi_1\right)
+\mathcal{L}^2\left(e^{2s\alpha_{\flat}}(s\xi_{\flat})^3\chi\left((t_0+t)\Delta \varphi_1-\Delta \varphi_2\right)\right)
\\
+\mathcal{L}^3\left(e^{2s\alpha_{\flat}}(s\xi_{\flat})^3\chi\left(\frac{(t_0+t)^2}{2}\Delta \varphi_1-(t_0+t)\Delta \varphi_2+\Delta \varphi_3\right)\right)\Bigg] \quad (n=3).
\end{multline}
We have $\zeta\in \mathbb{U}$ and thus \eqref{00.24} and \eqref{00.10} yield
\begin{equation}\label{00.27}
\int_0^\tau\int_{\omega_1} e^{2s\alpha_{\flat}}(s\xi_{\flat})^3\chi|\Delta \varphi|^2 \,dx\,dt=-\left(\Lambda^*\varphi^\tau,\zeta\right)_{\mathbb{U}}\leq \left\|\Lambda^*\varphi^\tau\right\|_{\mathbb{U}}\left\|\zeta\right\|_{\mathbb{U}}.
\end{equation}
Let us show that
\begin{equation}\label{00.28}
\left\|\zeta\right\|_{\mathbb{U}}^2\lesssim \int_0^\tau\int_\Omega e^{2s\alpha}(s\xi)^3|\Delta \varphi|^2 \,dx\,dt.
\end{equation}
From \eqref{00.25} and \eqref{00.26} and from the definition of $\mathbb{U}$ (see \eqref{00.45} and \eqref{00.02}), we deduce that $\left\|\zeta\right\|_{\mathbb{U}}$ involves 
terms of the form
$$
\partial_t^{i_1}\left(e^{2s\alpha_{\flat}}(s\xi_{\flat})^3\right)\partial_t^{i_2}\Delta^{1+i_3} \varphi
\quad \text{with} \quad i_1\leq n+2, \quad i_2+i_3\leq n+4.
$$
Since $t_0+t\in [0,T]$, the coefficients of these terms are bounded independently of $t_0$ and $\tau$.
We deduce from \eqref{00.13} that
$$
\left|\partial_t^{i_1}\left(e^{2s\alpha_{\flat}}(s\xi_{\flat})^3\right)\right|\lesssim e^{2s\alpha_{\flat}}(s\xi_{\sharp})^{10} \quad \text{in} \ (0,\tau) \quad (i_1\leq n+2).
$$
Consequently, for $i\in \{0,1,2\}$ and $t\in (0,\tau)$,
\begin{equation}\label{00.29}
\left\|\partial_t^i\zeta(t,\cdot)\right\|_{H^4(\omega_1)}\lesssim e^{2s\alpha_{\flat}}(s\xi_{\sharp})^{10}\left\|A^{n+5}\varphi(t)\right\|_{L^2(\Omega)^n}.
\end{equation}
On the other hand, since $2\alpha_{\flat}=\alpha_{\sharp}-\left(e^{\lambda}-1\right)^2\xi_{\sharp}$, we have
\begin{equation}\label{00.30}
e^{2s\alpha_{\flat}}(s\xi_{\sharp})^{10}
\lesssim e^{s\alpha_{\sharp}}(s\xi_{\sharp})^{3/2-4(n+4)/3}.
\end{equation}
Finally, applying \eqref{00.15}, we obtain
\begin{equation}\label{00.31}
\left\|e^{s\alpha_{\sharp}}(s\xi_{\sharp})^{3/2-4(n+4)/3}A^{n+5}\varphi\right\|_{L^2(0,\tau;L^2(\Omega)^n)}
\lesssim \left\|e^{s\alpha_{\sharp}}(s\xi_{\sharp})^{3/2}A\varphi\right\|_{L^2(0,\tau;L^2(\Omega)^n)}.
\end{equation}
Combining \eqref{00.29}, \eqref{00.30} and \eqref{00.31}, we find
$$
\left\|\zeta\right\|_{\mathbb{U}}^2\lesssim \int_0^{\tau} e^{2s\alpha_{\sharp}}(s\xi_{\sharp})^{3}\left\|A\varphi(t)\right\|_{L^2(\Omega)^n}^2 \,dt,
$$
and we deduce \eqref{00.28}. Combining \eqref{00.23}, \eqref{00.27} and \eqref{00.28}, we deduce \eqref{00.16}.
\end{proof}

\begin{Remark}\label{R03}
The explicit formula \eqref{00.00} for $c$ is not necessary in the above proof.
The key property is the following condition:
$$
\inf_{t\in [0,T]} \left|\det\left(c'(t),\ldots,c^{(n)}(t)\right)\right|>0.
$$
Indeed, by successive applications of $\mathcal{L}^*$, we obtain
$$
\left(\mathcal{L}^*\right)^k\Phi=(-1)^{k+1}\widetilde{c}^{(k)}(t)\cdot \Delta \varphi \quad (k\in \{1,\ldots,n\}).
$$
Consequently, denoting by $M(t)$ the matrix whose rows are $\widetilde{c}'(t),\ldots,\widetilde{c}^{(n)}(t)$, we have
$$
\Delta \varphi=M(t)^{-1}
\begin{bmatrix}
\mathcal{L}^*\Phi\\
-\left(\mathcal{L}^*\right)^2\Phi\\
\vdots\\
(-1)^{n+1}\left(\mathcal{L}^*\right)^n\Phi
\end{bmatrix},
$$
which generalizes \eqref{00.21} and \eqref{00.22}: all the components of $\Delta \varphi$ are recovered from $\Phi$ and its successive images under $\mathcal{L}^*$.
\end{Remark}

\begin{proof}[Proof of Proposition~\ref{P04}]
By standard techniques, we deduce from \eqref{00.16} that there exists $C>0$, independent of $I$, such that for any $\varphi^\tau\in L^2_\sigma(\Omega)$,
\begin{equation}\label{00.32}
\left\|e^{-\tau A}\varphi^\tau\right\|_{L^2(\Omega)^n}\leq Ce^{C/\tau^3}\left\|\Lambda^*\varphi^\tau\right\|_{\mathbb{U}}.
\end{equation}
Using classical duality arguments (see, for instance, \cite[Proposition 12.1.2, p.385]{MR2502023}), there exists
\begin{equation}\label{00.33}
\mathcal{K}^{\mathrm{S}}\in \mathcal{L}\left(L^2_\sigma(\Omega),\mathbb{U}\right)
\quad \text{with} \quad
\left\|\mathcal{K}^{\mathrm{S}}\right\|_{\mathcal{L}\left(L^2_\sigma(\Omega),\mathbb{U}\right)}\leq Ce^{C/\tau^3},
\end{equation}
such that for any $v^0\in L^2_\sigma(\Omega)$,  the solution of \eqref{00.04} with $z:=\mathcal{K}^{\mathrm{S}}v^0$ 
satisfies $v(\tau,\cdot)=0$.
\end{proof}

\section{Null controllability of the linearized system}\label{S05}
We recall that $r>n+2$, that $\omega_1\subset \omega$ and that $\overline{\theta}$ is defined by \eqref{00.90}. We set
$$
J:=\left(\frac{T}{3},\frac{2T}{3}\right),
$$
so that \eqref{00.92} holds in $\overline{J}\times \omega_1$.
In this section, we study the null controllability of the linear system \eqref{00.44}--\eqref{00.58}.
We follow the method of \cite{MR3023058}: we first control this system without source term, with a cost of the control bounded by $Ce^{C/|I|^3}$, and then 
we obtain a control with source terms in some weighted spaces adapted to this cost.

\subsection{Control without source term}
The method used to prove Proposition~\ref{P04} also applies to the heat equation: 
for a nonempty interval $I:=(t_0,t_1)\subset (0,T)$, we consider the system
\begin{equation}\label{00.35}
\left\{\begin{array}{ll}
\partial_t z-\gamma\Delta z=g & \text{in} \ I\times \Omega,\\
z=0 & \text{on} \ I\times \partial\Omega,\\
z(t_0,\cdot)=z^0 & \text{in} \ \Omega,
\end{array}\right.
\end{equation}
where $g\in \mathbb{U}_I$. We denote by $A_0:=-\Delta$ the Dirichlet Laplacian in $L^2(\Omega)$, with domain $\mathcal{D}(A_0):=H^2(\Omega)\cap H^1_0(\Omega)$.
For $z^0\in L^2(\Omega)$, we consider mild solutions of \eqref{00.35}, that is $z\in C^0([t_0,t_1];L^2(\Omega))$ satisfying
\begin{equation}\label{01.26}
z(t,\cdot):=e^{-\gamma(t-t_0)A_0}z^0+\int_{t_0}^t e^{-\gamma(t-s)A_0}g(s,\cdot) \,ds \quad (t\in [t_0,t_1]).
\end{equation}
We have the following result:
\begin{Proposition}\label{P03}
There exists $C>0$ such that for any nonempty interval $I:=(t_0,t_1)\subset (0,T)$, there exists
\begin{equation}\label{00.36}
\mathcal{K}^{\mathrm{H}}_{I}\in \mathcal{L}\left(L^2(\Omega),\mathbb{U}_I\right)
\quad \text{with} \quad
\left\|\mathcal{K}^{\mathrm{H}}_{I}\right\|_{\mathcal{L}\left(L^2(\Omega),\mathbb{U}_I\right)}\leq Ce^{C/|I|^3},
\end{equation}
such that for any $z^0\in L^2(\Omega)$, the solution $z$ of \eqref{00.35} with $g:=\mathcal{K}^{\mathrm{H}}_{I}z^0$ satisfies $z(t_1,\cdot)=0$.
\end{Proposition}

From \eqref{00.92}, for any nonempty interval $I\subset J$ and for any $z\in \mathbb{U}_{I}$,
\begin{equation}\label{00.62}
-\left(\Delta z\nabla \overline{\theta}+\Delta \overline{\theta}\nabla z\right)=-(x-c(t))\Delta z-\nabla (nz) \quad \text{in} \ I\times \Omega.
\end{equation}
Up to a gradient, the coupling term of \eqref{00.44} is thus the control of \eqref{00.46}.
We have $\mathbb{U}_I\subset C^1(\overline{I};H^4_0(\omega_1))$ and, since $n\leq 3$, $H^4(\omega_1)\subset W^{2,r}(\omega_1)$. Thus, $\mathbb{U}_I\subset \mathbb{X}_r(I)$ and there exists $C>0$ independent of $I$ such that
\begin{equation}\label{00.03}
\left\|z\right\|_{\mathbb{X}_r(I)}+\left\|\partial_t z-\gamma\Delta z\right\|_{L^r(I\times \omega)}\leq C\left\|z\right\|_{\mathbb{U}_I} \quad \left(z\in \mathbb{U}_I\right).
\end{equation}
Here, the constant $C$ is independent of $I$: the extension by $0$ of any $z\in \mathbb{U}_I$ belongs to $H^2(\mathbb{R};H^4_0(\omega_1))$, and this space is continuously embedded in $C^1_b(\mathbb{R};H^4_0(\omega_1))$.
\begin{Proposition}\label{P06}
There exists $C>0$ such that for any nonempty interval $I:=(t_0,t_1)\subset J$, there exists
\begin{equation}\label{00.63}
\mathcal{K}_{I}\in \mathcal{L}\left(\mathcal{V}_r\times \mathcal{Z}_r,L^r(I\times \omega)\right)
\quad \text{with} \quad
\left\|\mathcal{K}_{I}\right\|_{\mathcal{L}\left(\mathcal{V}_r\times \mathcal{Z}_r,L^r(I\times \omega)\right)}\leq Ce^{C/|I|^3},
\end{equation}
such that for any $(v^0,z^0)\in \mathcal{V}_r\times \mathcal{Z}_r$, the solution $(v,q,z)$ of \eqref{00.44}--\eqref{00.58} with $F=0$ and
$g:=\mathcal{K}_{I}(v^0,z^0)$ satisfies
$$
v(t_1,\cdot)=0, \quad z(t_1,\cdot)=0.
$$
\end{Proposition}
\begin{proof}
We set $t_*:=(t_0+t_1)/2$, $I_1:=(t_0,t_*)$ and $I_2:=(t_*,t_1)$. In $I_1$, we drive $z$ to $0$, and in $I_2$, we use $z$ to drive $v$ to $0$.
Let $(v^0,z^0)\in \mathcal{V}_r\times \mathcal{Z}_r$.

\medskip
\noindent {\bf Step 1.}
We set
$$
g:=\mathcal{K}^{\mathrm{H}}_{I_1}z^0\in \mathbb{U}_{I_1}.
$$
Since $\omega_1\subset \omega$, we have $g=1_{\omega}g$ and thus, from Proposition~\ref{P03}, the solution $z$ of \eqref{00.58} in $I_1$ with $F^{(2)}=0$ and with this control satisfies $z(t_*,\cdot)=0$.
Using \eqref{00.03} and \eqref{00.36},
$$
\left\|g\right\|_{L^r(I_1\times \omega)}\leq C\left\|g\right\|_{\mathbb{U}_{I_1}}\leq Ce^{C/|I|^3}\left\|z^0\right\|_{L^2(\Omega)}
\leq Ce^{C/|I|^3}\left\|z^0\right\|_{W^{2-2/r,r}(\Omega)}.
$$
Let $(v,q)$ be the corresponding solution of \eqref{00.44} in $I_1$ with $F^{(1)}=0$. From \eqref{00.60} and the above estimate,
\begin{equation}\label{00.64}
\left\|v(t_*,\cdot)\right\|_{W^{2-2/r,r}(\Omega)^n}+\left\|g\right\|_{L^r(I_1\times \omega)}\leq Ce^{C/|I|^3}\left\|(v^0,z^0)\right\|_{W^{2-2/r,r}(\Omega)^{n+1}}.
\end{equation}

\medskip
\noindent {\bf Step 2.}
Since $v(t_*,\cdot)\in \mathcal{V}_r\subset L^2_\sigma(\Omega)$, we can set
$$
z:=\mathcal{K}^{\mathrm{S}}_{I_2}v(t_*,\cdot)\in \mathbb{U}_{I_2}.
$$
We recall that, in that case, from \eqref{00.62}, the system \eqref{00.44} with $F^{(1)}=0$ can be written as \eqref{00.46}, with the pressure $p:=q+nz$.
Therefore, from Proposition~\ref{P04}, the solution $v$ of \eqref{00.46} in $I_2$ with the initial condition $v(t_*,\cdot)$ and with the above control satisfies ${v}(t_1,\cdot)=0$.
We set
$$
g:=\partial_t z-\gamma\Delta z \quad \text{in} \ I_2\times \Omega.
$$
Since $z\in \mathbb{U}_{I_2}$, we have $z(t_*,\cdot)=z(t_1,\cdot)=0$ and $g=1_{\omega}g$. Moreover, from \eqref{00.03}, \eqref{00.48} and \eqref{00.64}, we have $z\in \mathbb{X}_r(I_2)$ and
\begin{equation}\label{00.65}
\left\|g\right\|_{L^r(I_2\times \omega)}\leq C\left\|z\right\|_{\mathbb{U}_{I_2}}\leq Ce^{C/|I|^3}\left\|v(t_*,\cdot)\right\|_{L^2(\Omega)^n}\leq Ce^{C/|I|^3}\left\|(v^0,z^0)\right\|_{W^{2-2/r,r}(\Omega)^{n+1}}.
\end{equation}
Consequently, $z$ is the solution of \eqref{00.58} in $I_2$ with $F^{(2)}=0$, with a null initial condition and with the control $g$.
\end{proof}

\subsection{Control with source terms}
From \eqref{00.63}, there exists $C_1>0$ such that for any nonempty interval $I\subset J$,
\begin{equation}\label{00.49}
\left\|\mathcal{K}_{I}\right\|_{\mathcal{L}\left(\mathcal{V}_r\times \mathcal{Z}_r,L^r(I\times \omega)\right)}\leq e^{C_1/|I|^3}.
\end{equation}
We set
\begin{equation}\label{00.50}
\mu:=\left(\frac{3}{2}\right)^{1/6}, \quad \rho_0(t):=\exp\left(-\frac{3C_1}{(\mu-1)^3(2T/3-t)^3}\right), \quad \rho_1(t):=\rho_0(t)^2 \quad (t\in [T/3,2T/3)),
\end{equation}
and we consider the spaces
$$
\mathbb{F}_r:=\left\{F\in L^r(J;L^r(\Omega)^{n+1}) \ : \ \frac{F}{\rho_1}\in L^r(J;L^r(\Omega)^{n+1})\right\}, \quad \left\|F\right\|_{\mathbb{F}_r}:=\left\|\frac{F}{\rho_1}\right\|_{L^r(J;L^r(\Omega)^{n+1})},
$$
and
$$
\mathbb{X}_{r,\rho_0}:=\left\{(v,z)\in \mathbb{X}_r(J)^{n+1} \ : \ \left\|(v,z)\right\|_{\mathbb{X}_{r,\rho_0}}<\infty\right\},
$$
where
\begin{equation}\label{00.67}
\left\|(v,z)\right\|_{\mathbb{X}_{r,\rho_0}}:=\left\|\frac{\partial_t (v,z)}{\rho_0}\right\|_{L^r(J;L^r(\Omega)^{n+1})}+\left\|\frac{(v,z)}{\rho_0}\right\|_{L^r(J;W^{2,r}(\Omega)^{n+1})}+\left\|\frac{(v,z)}{\rho_0}\right\|_{L^\infty(J;W^{2-2/r,r}(\Omega)^{n+1})}.
\end{equation}
In what follows, we consider the system \eqref{00.44}--\eqref{00.58} in $J$.
\begin{Proposition}\label{P05}
There exist $C>0$ and $\mathcal{K}_{\mathbb{F}}\in \mathcal{L}\left(\mathcal{V}_r\times \mathcal{Z}_r\times \mathbb{F}_r,L^r(J\times \omega)\right)$ such that for any $(v^0,z^0)\in \mathcal{V}_r\times \mathcal{Z}_r$ and $F\in \mathbb{F}_r$, the solution $(v,q,z)$ of \eqref{00.44}--\eqref{00.58} in $J$ with $g:=\mathcal{K}_{\mathbb{F}}(v^0,z^0,F)$ satisfies
\begin{equation}\label{00.51}
\left\|(v,z)\right\|_{\mathbb{X}_{r,\rho_0}}+\left\|\frac{q}{\rho_0}\right\|_{L^r(J;W^{1,r}(\Omega))}+\left\|\frac{g}{\rho_0}\right\|_{L^r(J\times \omega)}
\leq C\left(\left\|(v^0,z^0)\right\|_{W^{2-2/r,r}(\Omega)^{n+1}}+\left\|F\right\|_{\mathbb{F}_r}\right).
\end{equation}
In particular, $v(2T/3,\cdot)=0$ and $z(2T/3,\cdot)=0$.
\end{Proposition}
\begin{proof}
We set
$$
t^{(j)}:=\frac{2T}{3}-\frac{T}{3\mu^j}, \quad \tau^{(j)}:=t^{(j+1)}-t^{(j)}, \quad I^{(j)}:=\left(t^{(j)},t^{(j+1)}\right) \quad (j\in \mathbb{N}),
$$
so that $t^{(0)}=T/3$ and $\left(t^{(j)}\right)_j$ is increasing and converges to $2T/3$.
We deduce from \eqref{00.50} that for $j\geq 1$,
\begin{equation}\label{00.52}
\rho_1\left(t^{(j-1)}\right)e^{C_1/\left(\tau^{(j)}\right)^3}=\rho_0\left(t^{(j+1)}\right) \quad (j\geq 1).
\end{equation}
Let $(v^0,z^0)\in \mathcal{V}_r\times \mathcal{Z}_r$ and $F\in \mathbb{F}_r$. We set $\left(v^{(0)},z^{(0)}\right):=(v^0,z^0)$ and we define by induction on $j\in \mathbb{N}$ the control $g$ in $I^{(j)}$ and $\left(v^{(j+1)},z^{(j+1)}\right)\in \mathcal{V}_r\times \mathcal{Z}_r$. If $\left(v^{(j)},z^{(j)}\right)$ is given, we set
$$
g:=\mathcal{K}_{I^{(j)}}\left(v^{(j)},z^{(j)}\right) \quad \text{in} \ I^{(j)}\times \omega,
$$
we denote by $(v,q,z)$ the solution of \eqref{00.44}--\eqref{00.58} in $I^{(j)}$ with the initial conditions $\left(v^{(j)},z^{(j)}\right)$, with this control and with the source term $F$, and we set $\left(v^{(j+1)},z^{(j+1)}\right):=(v,z)\left(t^{(j+1)},\cdot\right)$.

From Proposition~\ref{P06}, the solution of \eqref{00.44}--\eqref{00.58} in $I^{(j)}$ associated with $\left(v^{(j)},z^{(j)}\right)$, $g$ and a null source term vanishes at $t=t^{(j+1)}$.
Thus, $\left(v^{(j+1)},z^{(j+1)}\right)$ is the value at $t=t^{(j+1)}$ of the solution associated with null initial conditions, a null control and the source term $F$. Since $\rho_1$ is nonincreasing, \eqref{00.59} and \eqref{00.60} yield
\begin{equation}\label{00.53}
\left\|\left(v^{(j+1)},z^{(j+1)}\right)\right\|_{W^{2-2/r,r}(\Omega)^{n+1}}\leq C_0\left\|F\right\|_{L^r(I^{(j)};L^r(\Omega)^{n+1})}\leq C_0\rho_1\left(t^{(j)}\right)\left\|\frac{F}{\rho_1}\right\|_{L^r(I^{(j)};L^r(\Omega)^{n+1})}.
\end{equation}
On the other hand, since $\left|I^{(j)}\right|=\tau^{(j)}$, \eqref{00.60} and \eqref{00.49} yield
\begin{multline}\label{00.54}
\left\|(v,z)\right\|_{\mathbb{X}_r(I^{(j)})^{n+1}}+\left\|q\right\|_{L^r(I^{(j)};W^{1,r}(\Omega))}+\left\|g\right\|_{L^r(I^{(j)}\times \omega)}
\\
\leq (1+2C_0)e^{C_1/\left(\tau^{(j)}\right)^3}\left\|\left(v^{(j)},z^{(j)}\right)\right\|_{W^{2-2/r,r}(\Omega)^{n+1}}+C_0\rho_1\left(t^{(j)}\right)\left\|\frac{F}{\rho_1}\right\|_{L^r(I^{(j)};L^r(\Omega)^{n+1})}.
\end{multline}
For $j\geq 1$, we combine \eqref{00.54} with \eqref{00.53} (written for $j-1$ instead of $j$). Using \eqref{00.52} and 
$$
\rho_1\left(t^{(j)}\right)\leq \rho_1\left(t^{(j-1)}\right)\leq \rho_0\left(t^{(j+1)}\right),
$$ 
we obtain
$$
\left\|(v,z)\right\|_{\mathbb{X}_r(I^{(j)})^{n+1}}+\left\|q\right\|_{L^r(I^{(j)};W^{1,r}(\Omega))}+\left\|g\right\|_{L^r(I^{(j)}\times \omega)}
\leq C\rho_0\left(t^{(j+1)}\right)\left\|\frac{F}{\rho_1}\right\|_{L^r(t^{(j-1)},t^{(j+1)};L^r(\Omega)^{n+1})}.
$$
Since $\rho_0$ is nonincreasing, we have $\rho_0\geq \rho_0\left(t^{(j+1)}\right)$ in $\overline{I^{(j)}}$ and thus, for $j\geq 1$,
\begin{multline}\label{00.55}
\left\|\frac{\partial_t (v,z)}{\rho_0}\right\|_{L^r(I^{(j)};L^r(\Omega)^{n+1})}+\left\|\frac{(v,z)}{\rho_0}\right\|_{L^r(I^{(j)};W^{2,r}(\Omega)^{n+1})}+\left\|\frac{(v,z)}{\rho_0}\right\|_{C^0(\overline{I^{(j)}};W^{2-2/r,r}(\Omega)^{n+1})}
\\
+\left\|\frac{q}{\rho_0}\right\|_{L^r(I^{(j)};W^{1,r}(\Omega))}+\left\|\frac{g}{\rho_0}\right\|_{L^r(I^{(j)}\times \omega)}
\leq C\left\|\frac{F}{\rho_1}\right\|_{L^r(t^{(j-1)},t^{(j+1)};L^r(\Omega)^{n+1})}.
\end{multline}
For $j=0$, \eqref{00.54} and $\rho_0\geq \rho_0\left(t^{(1)}\right)>0$ in $\overline{I^{(0)}}$ yield that the left-hand side of \eqref{00.55} is bounded by
\begin{equation}\label{00.56}
C\left(\left\|(v^0,z^0)\right\|_{W^{2-2/r,r}(\Omega)^{n+1}}+\left\|\frac{F}{\rho_1}\right\|_{L^r(I^{(0)};L^r(\Omega)^{n+1})}\right).
\end{equation}

Taking the power $r$ of \eqref{00.55} and \eqref{00.56} and summing over $j\in \mathbb{N}$, we deduce that $g/\rho_0\in L^r(J\times \omega)$ and that the functions $g$ and $(v,q,z)$ constructed above satisfy \eqref{00.51}.
\end{proof}

\section{Proof of Theorem~\ref{T01}}\label{S07}
We recall that, with the change of unknowns \eqref{00.93}, it is sufficient to find a control $g\in L^r((0,T)\times \omega)$ and a solution $(v,q,z)$ of \eqref{00.94}--\eqref{00.95} such that $v(T,\cdot)=0$ and $z(T,\cdot)=0$.
We take $g=0$ in $(0,T/3)$, then we construct $g$ in $J$ in such a way that $v(2T/3,\cdot)=0$ and $z(2T/3,\cdot)=0$, and finally we take $g=0$ in $(2T/3,T)$.

\subsection{Estimates of the nonlinear terms}
We set
$$
N(v,z):=\left(N^{(1)}(v,z),N^{(2)}(v,z)\right),
$$
where $N^{(1)}$ and $N^{(2)}$ are defined by \eqref{00.96}. 
\begin{Lemma}\label{L04}
There exists
$C_2>0$ such that for any nonempty interval $I\subset (0,T)$ and for any $(v,z), (\widetilde{v},\widetilde{z})\in \mathbb{X}_r(I)^{n+1}$,
\begin{equation}\label{00.98}
\left\|N(v,z)-N(\widetilde{v},\widetilde{z})\right\|_{L^r(I;L^r(\Omega)^{n+1})}
\leq C_2\left(\left\|(v,z)\right\|_{\mathbb{X}_r(I)^{n+1}}+\left\|(\widetilde{v},\widetilde{z})\right\|_{\mathbb{X}_r(I)^{n+1}}\right)\left\|(v-\widetilde{v},z-\widetilde{z})\right\|_{\mathbb{X}_r(I)^{n+1}},
\end{equation}
and such that for any $(v,z), (\widetilde{v},\widetilde{z})\in \mathbb{X}_{r,\rho_0}$,
\begin{equation}\label{00.99}
\left\|N(v,z)-N(\widetilde{v},\widetilde{z})\right\|_{\mathbb{F}_r}
\leq C_2\left(\left\|(v,z)\right\|_{\mathbb{X}_{r,\rho_0}}+\left\|(\widetilde{v},\widetilde{z})\right\|_{\mathbb{X}_{r,\rho_0}}\right)\left\|(v-\widetilde{v},z-\widetilde{z})\right\|_{\mathbb{X}_{r,\rho_0}}.
\end{equation}
\end{Lemma}
\begin{proof}
Since $r>n+2$, we have $W^{2-2/r,r}(\Omega)\subset C^1(\overline{\Omega})$. Let $(v,z), (\widetilde{v},\widetilde{z})\in W^{2,r}(\Omega)^{n+1}$. We write
$$
(v\cdot \nabla)v-(\widetilde{v}\cdot \nabla)\widetilde{v}=((v-\widetilde{v})\cdot \nabla)v+(\widetilde{v}\cdot \nabla)(v-\widetilde{v}),
\quad
\Delta z\nabla z-\Delta \widetilde{z}\nabla \widetilde{z}=\Delta(z-\widetilde{z})\nabla z+\Delta \widetilde{z}\nabla(z-\widetilde{z}),
$$
$$
v\cdot \nabla z-\widetilde{v}\cdot \nabla \widetilde{z}=(v-\widetilde{v})\cdot \nabla z+\widetilde{v}\cdot \nabla(z-\widetilde{z}).
$$
Each term of the right-hand sides is the product of a function estimated in $L^\infty(\Omega)$ by a norm in $W^{2-2/r,r}(\Omega)$ and of a function estimated in $L^r(\Omega)$ by a norm in $W^{2,r}(\Omega)$. Thus, there exists a constant $C>0$, independent of $(v,z)$ and $(\widetilde{v},\widetilde{z})$, such that
\begin{multline}\label{00.97}
\left\|N(v,z)-N(\widetilde{v},\widetilde{z})\right\|_{L^r(\Omega)^{n+1}}
\\
\leq C\left(\left\|(v,z)\right\|_{W^{2-2/r,r}(\Omega)^{n+1}}+\left\|(\widetilde{v},\widetilde{z})\right\|_{W^{2-2/r,r}(\Omega)^{n+1}}\right)\left\|(v-\widetilde{v},z-\widetilde{z})\right\|_{W^{2,r}(\Omega)^{n+1}}
\\
+C\left(\left\|(v,z)\right\|_{W^{2,r}(\Omega)^{n+1}}+\left\|(\widetilde{v},\widetilde{z})\right\|_{W^{2,r}(\Omega)^{n+1}}\right)\left\|(v-\widetilde{v},z-\widetilde{z})\right\|_{W^{2-2/r,r}(\Omega)^{n+1}}.
\end{multline}

To obtain \eqref{00.98}, we apply \eqref{00.97} to $(v,z)(t,\cdot)$ and $(\widetilde{v},\widetilde{z})(t,\cdot)$ for almost every $t\in I$, and we take the norm in $L^r(I)$, using the definition \eqref{00.59} of the norm of $\mathbb{X}_r(I)$.
To obtain \eqref{00.99}, we proceed in the same way in $J$, after dividing \eqref{00.97} by $\rho_1(t)=\rho_0(t)^2$, and we use \eqref{00.67}.
\end{proof}
\begin{Remark}\label{R02}
The estimate \eqref{00.99} is where we use the relation $\rho_1=\rho_0^2$: the nonlinear terms being quadratic, they map the states given by Proposition~\ref{P05} into the space $\mathbb{F}_r$ of the source terms.
\end{Remark}

\subsection{End of the proof}
We first consider the system \eqref{00.94}--\eqref{00.95} without control in $(0,T/3)$.
We recall that  $C_0$ is the constant in Lemma~\ref{L03}.
\begin{Lemma}\label{L05}
There exists $\delta_1>0$ such that for any $(v^0,\theta^0)\in \mathcal{V}_r\times \mathcal{Z}_r$ with
$$
\left\|(v^0,\theta^0)\right\|_{W^{2-2/r,r}(\Omega)^{n+1}}\leq \delta_1,
$$
there exists
$$
(v,q,z)\in \mathbb{X}_r((0,T/3))^n\times L^r(0,T/3;W^{1,r}_\sharp(\Omega))\times \mathbb{X}_r((0,T/3))
$$
satisfying \eqref{00.94}--\eqref{00.95} in $(0,T/3)$ with $g=0$, and
\begin{equation}\label{00.37}
\left\|(v,z)\right\|_{\mathbb{X}_r((0,T/3))^{n+1}}\leq 2C_0\left\|(v^0,\theta^0)\right\|_{W^{2-2/r,r}(\Omega)^{n+1}}.
\end{equation}
\end{Lemma}
\begin{proof}
We set $R:=2C_0\left\|(v^0,\theta^0)\right\|_{W^{2-2/r,r}(\Omega)^{n+1}}$ and we denote by $\mathbb{B}_R$ the closed ball of $\mathbb{X}_r((0,T/3))^{n+1}$ centered at $0$ and of radius $R$.
For $(\widetilde{v},\widetilde{z})\in \mathbb{B}_R$, we set $\mathcal{T}(\widetilde{v},\widetilde{z}):=(v,z)$, where $(v,q,z)$ is the solution of \eqref{00.44}--\eqref{00.58} in $(0,T/3)$ with the initial conditions $(v^0,\theta^0)$, with $g=0$ and with $F:=N(\widetilde{v},\widetilde{z})$.
Assume $R\leq 1/(4C_0C_2)$. Since $N(0,0)=0$, \eqref{00.60} and \eqref{00.98} yield, for $(\widetilde{v},\widetilde{z})$, $(\widetilde{v}_1,\widetilde{z}_1)$, $(\widetilde{v}_2,\widetilde{z}_2)\in \mathbb{B}_R$,
$$
\left\|\mathcal{T}(\widetilde{v},\widetilde{z})\right\|_{\mathbb{X}_r((0,T/3))^{n+1}}\leq \frac{R}{2}+C_0C_2R^2\leq R,
$$
\begin{multline*}
\left\|\mathcal{T}(\widetilde{v}_1,\widetilde{z}_1)-\mathcal{T}(\widetilde{v}_2,\widetilde{z}_2)\right\|_{\mathbb{X}_r((0,T/3))^{n+1}}
\\
\leq 2C_0C_2R\left\|(\widetilde{v}_1-\widetilde{v}_2,\widetilde{z}_1-\widetilde{z}_2)\right\|_{\mathbb{X}_r((0,T/3))^{n+1}}
\leq \frac{1}{2}\left\|(\widetilde{v}_1-\widetilde{v}_2,\widetilde{z}_1-\widetilde{z}_2)\right\|_{\mathbb{X}_r((0,T/3))^{n+1}}.
\end{multline*}
Thus, $\mathcal{T}$ admits a fixed point $(v,z)\in \mathbb{B}_R$ and, with the corresponding pressure $q$, $(v,q,z)$ satisfies \eqref{00.94}--\eqref{00.95} in $(0,T/3)$ with $g=0$.
The result follows with $\delta_1:=1/(8C_0^2C_2)$.
\end{proof}

\begin{proof}[Proof of Theorem~\ref{T01}]
We denote by $C_3$ the constant $C$ of Proposition~\ref{P05} and by $\delta_1$ the constant of Lemma~\ref{L05}. We set
$$
\delta:=\min\left\{\delta_1,\frac{1}{16C_0C_2C_3^2}\right\}
$$
and we consider $(v^0,\theta^0)\in \mathcal{V}_r\times \mathcal{Z}_r$ such that $\left\|(v^0,\theta^0)\right\|_{W^{2-2/r,r}(\Omega)^{n+1}}\leq \delta$.

\medskip
\noindent {\bf Step 1: the interval $(0,T/3)$.}
From Lemma~\ref{L05}, there exists $(v,q,z)$ satisfying \eqref{00.94}--\eqref{00.95} in $(0,T/3)$ with $g=0$ and, from \eqref{00.59} and \eqref{00.37},
\begin{equation}\label{00.38}
R:=\left\|(v,z)(T/3,\cdot)\right\|_{W^{2-2/r,r}(\Omega)^{n+1}}\leq 2C_0\delta.
\end{equation}

\medskip
\noindent {\bf Step 2: the interval $J=(T/3,2T/3)$.}
We denote by $\mathbb{B}_R$ the closed ball of $\mathbb{F}_r$ centered at $0$ and of radius $R$.
For $F\in \mathbb{B}_R$, we set $g_F:=\mathcal{K}_{\mathbb{F}}\left((v,z)(T/3,\cdot),F\right)$, we denote by $(v_F,q_F,z_F)$ the solution of \eqref{00.44}--\eqref{00.58} in $J$ with the initial conditions $(v,z)(T/3,\cdot)$, with the control $g_F$ and with the source term $F$, and we set
$$
\mathcal{T}(F):=N(v_F,z_F).
$$
From \eqref{00.51},
\begin{equation}\label{00.39}
\left\|(v_F,z_F)\right\|_{\mathbb{X}_{r,\rho_0}}\leq 2C_3R.
\end{equation}
The above estimate combined with \eqref{00.99}, \eqref{00.38} and the definition of $\delta$ yields that
$$
\left\|\mathcal{T}(F)\right\|_{\mathbb{F}_r}\leq 4C_2C_3^2R^2\leq R.
$$
Now, let $F_1, F_2\in \mathbb{B}_R$. Then $(v_{F_1}-v_{F_2},q_{F_1}-q_{F_2},z_{F_1}-z_{F_2})$ is the solution of \eqref{00.44}--\eqref{00.58} in $J$ with null initial conditions, with the control $\mathcal{K}_{\mathbb{F}}(0,0,F_1-F_2)$ and with the source term $F_1-F_2$. Thus, from \eqref{00.51},
$$
\left\|(v_{F_1}-v_{F_2},z_{F_1}-z_{F_2})\right\|_{\mathbb{X}_{r,\rho_0}}\leq C_3\left\|F_1-F_2\right\|_{\mathbb{F}_r}.
$$
Combining this estimate with \eqref{00.99}, \eqref{00.39} and \eqref{00.38}, we obtain
$$
\left\|\mathcal{T}(F_1)-\mathcal{T}(F_2)\right\|_{\mathbb{F}_r}\leq 4C_2C_3^2R\left\|F_1-F_2\right\|_{\mathbb{F}_r}\leq \frac{1}{2}\left\|F_1-F_2\right\|_{\mathbb{F}_r}.
$$
Thus, $\mathcal{T}$ is a contraction of $\mathbb{B}_R$ and it admits a fixed point $F$. We set
$$
g:=g_F, \quad (v,q,z):=(v_F,q_F,z_F) \quad \text{in} \ J.
$$
Since $F=N(v,z)$, $(v,q,z)$ satisfies the equations of \eqref{00.94}--\eqref{00.95} in $J$, $(v,z)$ is continuous at $t=T/3$ and, from Proposition~\ref{P05}, $v(2T/3,\cdot)=0$ and $z(2T/3,\cdot)=0$.

\medskip
\noindent {\bf Step 3: conclusion.}
We recall that $g=0$ in $(0,T/3)$ and we set $g:=0$ and $(v,q,z):=0$ in $(2T/3,T)$.
Since $(v,z)$ is continuous at $t=T/3$ and at $t=2T/3$ and since $N(0,0)=0$, we have obtained a control $g\in L^r((0,T)\times \omega)$ and a solution
$$
(v,q,z)\in \mathbb{X}_r((0,T))^n\times L^r(0,T;W^{1,r}_\sharp(\Omega))\times \mathbb{X}_r((0,T))
$$
of \eqref{00.94}--\eqref{00.95} such that $v(T,\cdot)=0$ and $z(T,\cdot)=0$.
Coming back to \eqref{00.93}, $\left(v,\overline{P}+q,\overline{\theta}+z\right)$ is a solution of \eqref{00.85}--\eqref{00.86} with the control $h:=\overline{h}+g+v\cdot \nabla \overline{\theta}\in L^r((0,T)\times \omega)$, and it satisfies \eqref{00.87}.
\end{proof}

\section{Director fields with values in \texorpdfstring{$\mathbb{S}^2$}{S2}}\label{S08}
In this section, we consider the system \eqref{00.68}--\eqref{00.69} with director fields
$$
d, d^*\in \mathbb{S}^2:=\left\{d\in \mathbb{R}^3 \ : \ |d|=1\right\}.
$$ 
The control $f$ takes its values in $\mathbb{R}^3$ and satisfies \eqref{00.70}.
We denote by $(e_1,e_2,e_3)$ the canonical basis of $\mathbb{R}^3$ and up to a rotation, we can assume that $d^*=e_1$.
We look for the director field in the form
\begin{equation}\label{01.00}
d= \begin{bmatrix}
\cos \theta_1 \cos \theta_2 \\ \sin \theta_1  \cos \theta_2 \\ \sin \theta_2
\end{bmatrix},
\end{equation}
where $\theta_1$ and $\theta_2$ are scalar functions, with $|\theta_2|<\pi/2$. We also set
\begin{equation}\label{01.01}
E_1:=\begin{bmatrix}
-\sin \theta_1 \\ \cos \theta_1 \\ 0
\end{bmatrix},
\quad
E_2:= \begin{bmatrix}
-\cos \theta_1 \sin \theta_2
\\
-\sin \theta_1 \sin \theta_2
\\
\cos \theta_2
\end{bmatrix},
\end{equation}
so that $\left(d,E_1,E_2\right)$ is an orthonormal basis of $\mathbb{R}^3$. Moreover, $\theta_1=\theta_2=0$ corresponds to the constant director $d^*=e_1$.
For the initial condition, we recall that $r>n+2$ and we assume that
$$
d^0\in W^{2-2/r,r}(\Omega)^3, \quad \left|d^0\right|=1 \quad \text{in} \ \Omega, \quad d^0=d^* \quad \text{on} \ \partial\Omega.
$$
As in Section~\ref{S04}, if $\left\|d^0-e_1\right\|_{W^{2-2/r,r}(\Omega)^3}$ is sufficiently small, then $d^0_1>0$ in $\overline{\Omega}$ and we can set
\begin{equation}\label{01.02}
\theta_1^0:=\arctan\left(\frac{d^0_2}{d^0_1}\right), \quad \theta_2^0:=\arcsin\left(d^0_3\right),
\end{equation}
so that 
$$
d^0= \begin{bmatrix}
\cos \theta_1^0 \cos \theta_2^0 \\ \sin \theta_1^0  \cos \theta_2^0 \\ \sin \theta_2^0
\end{bmatrix}
\quad \text{in} \ \Omega,
\quad \text{and} \quad 
\theta_1^0=\theta_2^0=0 \ \text{on} \ \partial\Omega.
$$
Moreover, we have $\theta_1^0,\theta_2^0\in W^{2-2/r,r}(\Omega)$ and
\begin{equation}\label{01.03}
\left\|\left(\theta_1^0,\theta_2^0\right)\right\|_{W^{2-2/r,r}(\Omega)^2}\leq C\left\|d^0-d^*\right\|_{W^{2-2/r,r}(\Omega)^3},
\end{equation}
for some constant $C>0$ independent of $d^0$.

Differentiating \eqref{01.00} and \eqref{01.01}, we obtain, for $i\in \{1,\ldots,n\}$,
\begin{equation}\label{01.04}
\partial_t d=(\cos \theta_2)\left(\partial_t \theta_1\right)E_1+\left(\partial_t \theta_2\right)E_2, \quad
\partial_{x_i} d=(\cos \theta_2)\left(\partial_{x_i} \theta_1\right)E_1+\left(\partial_{x_i} \theta_2\right)E_2,
\end{equation}
\begin{equation}\label{01.05}
\partial_{x_i} E_1=-\left(\partial_{x_i} \theta_1\right)\left((\cos \theta_2)d-(\sin \theta_2)E_2\right), \quad
\partial_{x_i} E_2=-\left(\partial_{x_i} \theta_2\right)d-(\sin \theta_2)\left(\partial_{x_i} \theta_1\right)E_1.
\end{equation}
In particular,
\begin{equation}\label{01.06}
|\nabla d|^2=\left(\cos^2 \theta_2\right)|\nabla \theta_1|^2+|\nabla \theta_2|^2.
\end{equation}
Differentiating once more the second relation of \eqref{01.04} and using \eqref{01.05}, we find
\begin{multline*}
\partial_{x_i}^2 d=\left((\cos \theta_2)\partial_{x_i}^2 \theta_1-2(\sin \theta_2)\partial_{x_i} \theta_1\partial_{x_i} \theta_2\right)E_1
+\left(\partial_{x_i}^2 \theta_2+(\sin \theta_2\cos \theta_2)\left|\partial_{x_i} \theta_1\right|^2\right)E_2
\\
-\left(\left(\cos^2 \theta_2\right)\left|\partial_{x_i} \theta_1\right|^2+\left|\partial_{x_i} \theta_2\right|^2\right)d.
\end{multline*}
Summing over $i\in \{1,\ldots,n\}$ and using \eqref{01.06}, we obtain
\begin{equation}\label{01.07}
\Delta d+|\nabla d|^2d=(\cos \theta_2)\left(\Delta \theta_1-2(\tan \theta_2)\nabla \theta_1\cdot \nabla \theta_2\right)E_1+\left(\Delta \theta_2+(\sin \theta_2\cos \theta_2)|\nabla \theta_1|^2\right)E_2.
\end{equation}
Thus, the above relation and \eqref{01.04} yield
\begin{multline}\label{01.13}
\partial_t d-\gamma\Delta d+(v\cdot \nabla)d-\gamma|\nabla d|^2d
=(\cos \theta_2)\left(\partial_t \theta_1-\gamma\Delta \theta_1+v\cdot \nabla \theta_1+2\gamma(\tan \theta_2)\nabla \theta_1\cdot \nabla \theta_2\right)E_1
\\
+\left(\partial_t \theta_2-\gamma\Delta \theta_2+v\cdot \nabla \theta_2-\gamma(\sin \theta_2\cos \theta_2)|\nabla \theta_1|^2\right)E_2.
\end{multline}
Moreover, from \eqref{00.70} and since $\cos \theta_2>0$, the control can be written
\begin{equation}\label{01.08}
f=(\cos \theta_2)h_1E_1+h_2E_2,
\end{equation}
where $h_1$ and $h_2$ are scalar controls.
We deduce that $\theta_1$, $\theta_2$ satisfy the equations
\begin{align*}
\partial_t \theta_1-\gamma\Delta \theta_1+v\cdot \nabla \theta_1=-2\gamma(\tan \theta_2)\nabla \theta_1\cdot \nabla \theta_2+1_{\omega}h_1 \quad \text{in} \ (0,T)\times \Omega,\\
\partial_t \theta_2-\gamma\Delta \theta_2+v\cdot \nabla \theta_2=\gamma(\sin \theta_2\cos \theta_2)|\nabla \theta_1|^2+1_{\omega}h_2 \quad \text{in} \ (0,T)\times \Omega.
\end{align*}
For the coupling term in the momentum equation, we have, for every $i\in \{1,\ldots,n\}$,
$$
\left[\div \left(\nabla d\odot \nabla d\right)\right]_i=\sum_{j=1}^n \partial_{x_j}\left(\partial_{x_i} d\cdot \partial_{x_j} d\right)
=\sum_{j=1}^n \partial_{x_i}\partial_{x_j} d\cdot \partial_{x_j} d+\partial_{x_i} d\cdot \Delta d=\frac{1}{2}\partial_{x_i}|\nabla d|^2+\partial_{x_i} d\cdot \Delta d.
$$
Since $\partial_{x_i} d\cdot d=0$, we have $\partial_{x_i} d\cdot \Delta d=\partial_{x_i} d\cdot \left(\Delta d+|\nabla d|^2d\right)$ and we deduce from \eqref{01.04} and \eqref{01.07} that
$$
\partial_{x_i} d\cdot \Delta d=\left(\cos^2 \theta_2\right)\left(\Delta \theta_1-2(\tan \theta_2)\nabla \theta_1\cdot \nabla \theta_2\right)\partial_{x_i} \theta_1+\left(\Delta \theta_2+(\sin \theta_2\cos \theta_2)|\nabla \theta_1|^2\right)\partial_{x_i} \theta_2.
$$
Hence,
\begin{equation}\label{01.10}
\div \left(\nabla d\odot \nabla d\right)=\frac{1}{2}\nabla |\nabla d|^2+\left(\cos^2 \theta_2\right)\Delta \theta_1\nabla \theta_1+\Delta \theta_2\nabla \theta_2-M(\theta_1,\theta_2),
\end{equation}
where 
$$
M(\theta_1,\theta_2):=(\sin \theta_2\cos \theta_2)\left(2(\nabla \theta_1\cdot \nabla \theta_2)\nabla \theta_1-|\nabla \theta_1|^2\nabla \theta_2\right).
$$
We introduce the modified pressure $P:=p+\frac{1}{2}|\nabla d|^2$.
Combining the above computations, we are led to consider the following system for the fluid velocity $v$ and the angles $\theta_1$ and $\theta_2$:
\begin{equation}\label{01.14}
\left\{\begin{array}{ll}
\partial_t v-\Delta v+(v\cdot \nabla)v+\nabla P=-\left(\cos^2 \theta_2\right)\Delta \theta_1\nabla \theta_1-\Delta \theta_2\nabla \theta_2 +M(\theta_1,\theta_2)& \text{in} \ (0,T)\times \Omega,\\
\div v=0 & \text{in} \ (0,T)\times \Omega,\\
v=0 & \text{on} \ (0,T)\times \partial\Omega,\\
v(0,\cdot)=v^0 & \text{in} \ \Omega,
\end{array}\right.
\end{equation}
\begin{equation}\label{01.15}
\left\{\begin{array}{ll}
\partial_t \theta_1-\gamma\Delta \theta_1+v\cdot \nabla \theta_1=-2\gamma(\tan \theta_2)\nabla \theta_1\cdot \nabla \theta_2+1_{\omega}h_1 & \text{in} \ (0,T)\times \Omega,\\
\partial_t \theta_2-\gamma\Delta \theta_2+v\cdot \nabla \theta_2=\gamma(\sin \theta_2\cos \theta_2)|\nabla \theta_1|^2+1_{\omega}h_2 & \text{in} \ (0,T)\times \Omega,\\
\theta_1=\theta_2=0 & \text{on} \ (0,T)\times \partial\Omega,\\
\theta_1(0,\cdot)=\theta_1^0, \quad \theta_2(0,\cdot)=\theta_2^0 & \text{in} \ \Omega.
\end{array}\right.
\end{equation}
Using the definition \eqref{00.90}, \eqref{00.91} of $\overline{\theta}$, $\overline{P}$ and $\overline{h}$, we can check that
$(v,P,\theta_1,\theta_2)=(0,\overline{P},\overline{\theta},0)$ is a solution of the above system with $h_1=\overline{h}$ and $h_2=0$.

As in Section~\ref{S06}, we consider the change of unknowns
\begin{equation}\label{01.16}
\theta_1=\overline{\theta}+z_1, \quad \theta_2=z_2, \quad P=\overline{P}+q,
\end{equation}
\begin{equation}\label{01.17}
h_1=\overline{h}+g_1+v\cdot \nabla \overline{\theta}+2\gamma(\tan z_2)\nabla \overline{\theta}\cdot \nabla z_2,
\quad
h_2=g_2-\gamma(\sin z_2\cos z_2)\left(\left|\nabla \overline{\theta}\right|^2+2\nabla \overline{\theta}\cdot \nabla z_1\right),
\end{equation}
where $q$ is the new pressure and $g_1$, $g_2$ are the new controls.
Since the support of $\overline{\theta}$ is included in $[0,T]\times \omega$ (see Section~\ref{S06}), all the terms of \eqref{01.17}, except $g_1$ and $g_2$, vanish outside $[0,T]\times \omega$.
Using also that $\nabla \overline{P}=-\Delta \overline{\theta}\nabla \overline{\theta}$ and that $\overline{h}=\partial_t \overline{\theta}-\gamma\Delta \overline{\theta}$, we check that $(v,P,\theta_1,\theta_2)$ is a solution of \eqref{01.14}--\eqref{01.15} with the controls $h_1$, $h_2$ if and only if $(v,q,z_1,z_2)$ is a solution of the following system with the controls $g_1$, $g_2$:
\begin{equation}\label{01.18}
\left\{\begin{array}{ll}
\partial_t v-\Delta v+\nabla q=-\left(\Delta z_1\nabla \overline{\theta}+\Delta \overline{\theta}\nabla z_1\right)+N^{(1)}(v,z_1,z_2) & \text{in} \ (0,T)\times \Omega,\\
\div v=0 & \text{in} \ (0,T)\times \Omega,\\
v=0 & \text{on} \ (0,T)\times \partial\Omega,\\
v(0,\cdot)=v^0 & \text{in} \ \Omega,
\end{array}\right.
\end{equation}
\begin{equation}\label{01.19}
\left\{\begin{array}{ll}
\partial_t z_1-\gamma\Delta z_1=1_{\omega}g_1+N^{(2)}(v,z_1,z_2) & \text{in} \ (0,T)\times \Omega,\\
\partial_t z_2-\gamma\Delta z_2=1_{\omega}g_2+N^{(3)}(v,z_1,z_2) & \text{in} \ (0,T)\times \Omega,\\
z_1=z_2=0 & \text{on} \ (0,T)\times \partial\Omega,\\
z_1(0,\cdot)=\theta_1^0, \quad z_2(0,\cdot)=\theta_2^0 & \text{in} \ \Omega,
\end{array}\right.
\end{equation}
where
\begin{equation}\label{01.20}
N^{(1)}(v,z_1,z_2):=-(v\cdot \nabla)v-\Delta z_1\nabla z_1-\Delta z_2\nabla z_2+\left(\sin^2 z_2\right)\Delta \left(\overline{\theta}+z_1\right)\nabla \left(\overline{\theta}+z_1\right)+M\left(\overline{\theta}+z_1,z_2\right),
\end{equation}
\begin{equation}\label{01.21}
N^{(2)}(v,z_1,z_2):=-v\cdot \nabla z_1-2\gamma(\tan z_2)\nabla z_1\cdot \nabla z_2,
\quad
N^{(3)}(v,z_1,z_2):=-v\cdot \nabla z_2+\gamma(\sin z_2\cos z_2)|\nabla z_1|^2.
\end{equation}
The system \eqref{01.18}--\eqref{01.19} has the same structure as \eqref{00.94}--\eqref{00.95}, and we can prove its local null controllability by following the proof of Theorem~\ref{T01}. 
Indeed, its linear part is composed of the system \eqref{00.44}--\eqref{00.58} for $(v,z_1)$ and of a heat equation for $z_2$ which is independent of $(v,z_1)$, and the nonlinear terms \eqref{01.20}--\eqref{01.21} vanish at order $2$ at $(v,z_1,z_2)=0$, so that they satisfy estimates similar to \eqref{00.98} and \eqref{00.99} if $(v,z_1,z_2)$ is small enough.
We thus obtain the following result.
\begin{Theorem}\label{T02}
Let $r>n+2$. There exists $\delta>0$ such that for any 
$$
(v^0,\theta_1^0,\theta_2^0)\in W^{2-2/r,r}(\Omega)^n\times W^{2-2/r,r}(\Omega)^2
$$ 
satisfying
\begin{align*}
\div v^0=0 \quad \text{in} \ \Omega, \quad v^0=0 \quad \text{and} \quad \theta_1^0=\theta_2^0=0 \quad \text{on} \ \partial\Omega,
\\
\left\|v^0\right\|_{W^{2-2/r,r}(\Omega)^n}+\left\|\left(\theta_1^0,\theta_2^0\right)\right\|_{W^{2-2/r,r}(\Omega)^2}\leq \delta,
\end{align*}
there exist two scalar controls $h_1,h_2\in L^r((0,T)\times \omega)$ and a solution
$$
(v,\theta_1,\theta_2)\in W^{1,r}(0,T;L^r(\Omega)^{n+2})\cap L^r(0,T;W^{2,r}(\Omega)^{n+2}), \quad P\in L^r(0,T;W^{1,r}(\Omega)),
$$
of \eqref{01.14}--\eqref{01.15}, with $|\theta_2|<\pi/2$ in $[0,T]\times \overline{\Omega}$, such that
\begin{equation}\label{01.23}
v(T,\cdot)=0, \quad \theta_1(T,\cdot)=\theta_2(T,\cdot)=0 \quad \text{in} \ \Omega.
\end{equation}
\end{Theorem}
As in Section~\ref{S04}, we deduce from Theorem~\ref{T02} the local exact controllability of \eqref{00.68}--\eqref{00.69} to $(0,d^*)$ for director fields with values in $\mathbb{S}^2$.
\begin{Corollary}\label{C02}
Let $r>n+2$ and $d^*\in \mathbb{S}^2$. There exists $\varepsilon>0$ such that for any $(v^0,d^0)\in W^{2-2/r,r}(\Omega)^n\times W^{2-2/r,r}(\Omega)^3$ satisfying
\begin{gather*}
\div v^0=0 \quad \text{and} \quad \left|d^0\right|=1 \quad \text{in} \ \Omega, \quad v^0=0 \quad \text{and} \quad d^0=d^* \quad \text{on} \ \partial\Omega,
\\
\left\|v^0\right\|_{W^{2-2/r,r}(\Omega)^n}+\left\|d^0-d^*\right\|_{W^{2-2/r,r}(\Omega)^3}\leq \varepsilon,
\end{gather*}
there exist a control $f\in L^r((0,T)\times \omega)^3$ and a solution
$$
(v,d)\in W^{1,r}(0,T;L^r(\Omega)^{n+3})\cap L^r(0,T;W^{2,r}(\Omega)^{n+3}), \quad p\in L^r(0,T;W^{1,r}(\Omega)),
$$
of \eqref{00.68}--\eqref{00.69} satisfying \eqref{00.71}.
\end{Corollary}
The proof is the same as the proof of Corollary~\ref{C01}: we define $\left(\theta_1^0,\theta_2^0\right)$ by \eqref{01.02}, we apply Theorem~\ref{T02} by using \eqref{01.03}, and we define $d$ by \eqref{01.00}, $f$ by \eqref{01.08} and $p:=P-\frac{1}{2}|\nabla d|^2$.

\subsection*{Data availability} Data sharing is not applicable to this article as no datasets were generated or analyzed during the current study.

\subsection*{Conflict of interest}
 On behalf of all authors, the corresponding author states that there is no conflict of interest.

\vspace{.1in}
\noindent{\bf Acknowledgments:} A.R. has been partially supported by the Basque Government through the BERC 2026--2029 program and by the Spanish State Research Agency through BCAM Severo Ochoa CEX2021-001142-S and through project PID2023-146764NB-I00 funded by MICIU/AEI/10.13039/501100011033 and cofunded by the European Union. A.R. is supported by the Grant RYC2022-036183-I funded by MICIU/AEI/10.13039/501100011033 and by ESF+. T.T. was partially supported by the French National Research Agency (ANR), Project COINS, ANR-26-CE40-7933-01. This work was started while T.T. was visiting BCAM, and he would like to thank BCAM for its hospitality.

\bibliographystyle{plain}
\bibliography{references}

\end{document}